\documentclass[12pt,reqno]{amsart}

\usepackage{amsfonts,amsmath,amsthm}
\usepackage{amssymb,epsfig}
\usepackage{enumerate} 
\usepackage{booktabs}

\usepackage{amsmath}
\allowdisplaybreaks[2]%

\usepackage[text={425pt,650pt},centering]{geometry}
\usepackage{graphicx}
\usepackage{epsfig}
\usepackage{tikz}
\usepackage{tikz-cd}
\usepackage{caption}
\usepackage{array}
\usepackage{varwidth}
\usepackage{color} %color
\definecolor{vert}{rgb}{0,0.6,0}

\numberwithin{figure}{section}

\theoremstyle{plain}
\newtheorem{theorem}{Theorem}[section]

\newtheorem{lem}[theorem]{Lemma}
\newtheorem{cor}[theorem]{Corollary}

\newtheorem{prop}[theorem]{Proposition}
\theoremstyle{remark}
\newtheorem{rem}{\bf{Remark}}
\numberwithin{equation}{section}

\newcommand{\E}{\mathbb{E}}

\newcommand{\R}{\mathbb{R}}

\newcommand{\T}{\mathbb{T}}

\newcommand{\cA}{\mathcal{A}}

\newcommand{\e}{\varepsilon}
\newcommand{\Hbar}{\overline H}
\newcommand{\Lbar}{\overline L}
\newcommand{\Lip}{\operatorname{Lip}}
\newcommand{\osc}{\operatorname{osc}}
\newcommand{\diver}{\operatorname{div}}
\newcommand{\tr}{\operatorname{tr}}

\newcommand{\Eeps}{\mathcal E_\e}
\newcommand{\norm}[1]{\left\lVert#1\right\rVert}

\newcommand{\dd}{\,\mathrm d}

\newcommand{\del}{\delta}

\newcommand{\Del}{\Delta}

\usepackage[hidelinks]{hyperref}
\begin{document}

\title[Sharp rates for viscous homogenization]
{Sharp Rates for Homogenization of Viscous Hamilton--Jacobi Equations with Power-Law Kinetic Energy}

\author[A. Calderon]{Adrian D. Calderon}
\author[L. Chen]{Luoyueping Chen}
\author[Y. Chen]{Yiwei Chen}
\author[S. Park]{Seho Park}
\author[J. Qi]{Junkai Qi}

\address[Adrian D. Calderon]
{Department of Mathematics, University of Wisconsin--Madison,
480 Lincoln Drive, Madison, WI 53706, USA}
\email{adrian.calderon@wisc.edu}

\address[Luoyueping Chen]
{Department of Mathematics, University of Wisconsin--Madison,
480 Lincoln Drive, Madison, WI 53706, USA}
\email{lchen698@wisc.edu}

\address[Yiwei Chen]
{Department of Mathematics, University of Wisconsin--Madison,
480 Lincoln Drive, Madison, WI 53706, USA}
\email{ychen2523@wisc.edu}

\address[Seho Park]
{Department of Mathematics, University of Wisconsin--Madison,
480 Lincoln Drive, Madison, WI 53706, USA}
\email{park646@wisc.edu}

\address[Junkai Qi]
{Department of Mathematics, University of Wisconsin--Madison,
480 Lincoln Drive, Madison, WI 53706, USA}
\email{jqi64@wisc.edu}

\date{\today}

\begin{abstract}
We study optimal convergence rates for periodic homogenization of viscous Hamilton--Jacobi equations with Hamiltonians $H(y,p)=|p|^m/m+V(y)$, where $m>1$ and $V$ is periodic and Lipschitz. The viscosity coefficient and spatial oscillation scale are both $\varepsilon$, and the initial data are arbitrary globally Lipschitz functions. The main difficulty is how microscopic oscillations and vanishing diffusion interact with degenerate or singular Hamiltonian curvature.  For $m>2$ and constant potentials, we prove the sharp rate $O(\varepsilon^{m/[2(m-1)]})$ on fixed time intervals. For $m>2$ and nonconstant potentials, we obtain the improved rate $O(\varepsilon|\log\varepsilon|)$. The nonconstant potential induces uniform convexity of the effective Hamiltonian on bounded momentum sets through the cell problem. For $1<m<2$, we establish the same sharp rate $O(\e|\log \e|)$ for both constant and nonconstant potentials.
\end{abstract}

\maketitle

\section{Introduction}\label{sec:introduction}

\subsection{Setting}

We study the interaction between periodic homogenization and vanishing viscosity for Hamilton--Jacobi equations with power kinetic energy. Let $\T^n=\R^n/\mathbb Z^n$ be the $n$-dimensional flat torus. For $m>1$ fixed, we consider 
\begin{equation}\label{eq:setting}
    F(p)=\frac{|p|^m}{m},\qquad H(y,p)=F(p)+V(y),\qquad
    V\in W^{1,\infty}(\T^n),
\end{equation}
where $p,y \in \R^n$. For a Lipschitz initial data $g:\R^n\to\R$, consider
\begin{equation}\label{eq:CP}
\begin{cases}
    u^\e_t+F(Du^\e)+V(x/\e)=\e\Delta u^\e &\text{in }\R^n\times(0,\infty),\\
    u^\e(x,0)=g(x)&\text{on }\R^n.
\end{cases}
\end{equation}
The spatial period and the viscosity vanish at the same scale, i.e., the critical scale. In this regime, the effective Hamiltonian $\Hbar$ is determined by the elliptic cell problem
\begin{equation}\label{eq:cell}
    -\Delta_y\chi(y,p)+F(p+D_y\chi(y,p))+V(y)=\Hbar(p),
    \qquad \int_{\T^n}\chi(y,p)\dd y=0.
\end{equation}
For each $p\in\R^n$, the normalization selects a unique corrector $\chi(\cdot,p)$. The locally uniform limit of $u^\e$ solves an effective equation
\begin{equation}\label{eq:effective}
\begin{cases}
    u_t+\Hbar(Du)=0 &\text{in }\R^n\times(0,\infty),\\
    u(x,0)=g(x) &\text{on } \R^n.
\end{cases}
\end{equation}
For background on well-posedness, existence of correctors for the cell problem, and periodic homogenization to the effective equation, see \cite{Evans,AT}. We work with solutions satisfying $u^\e-g,\ u-g\in L^\infty(\R^n\times[0,T])$ for every finite $T$ (see Appendix~\ref{app:comparison} for the comparison principle).

The purpose of this work is to determine the optimal rates of convergence of the microscopic solution $u^\e$ to the effective solution $u$ for varying $m>1$, that is finding the optimal modulus $\omega_m(\e)$ such that 
\[
    \norm{u^\e-u}_{L^\infty(\R^n\times[0,T])} \le \omega_m(\e),
\]
for $T>0$ fixed. Thus, completing the classification of quantitative rates for Hamilton--Jacobi equations with such superlinear power kinetic energy.

For general periodic Hamiltonians at the critical scaling, the sharp error on fixed time intervals is of order $O(\sqrt{\e})$, see ~\cite{QSTY}. In the quadratic mechanical case ($m=2$), the sharp rate of order $O(\e|\log\e|)$ was established in ~\cite{LTY}. A natural question arises: which Hamiltonians attain intermediate rates? Identifying them helps explain how homogenization and vanishing viscosity interact at the critical scaling.

For constant potentials, the problem reduces to vanishing viscosity. We prove that the sharp order is $O(\e^{m/[2(m-1)]})$ for $m>2$. Varying $m$ realizes every intermediate power $\e^\alpha$ with $1/2<\alpha<1$. Together with the sharp \(\varepsilon^{1/2}\) example in~\cite{QSTY}, this shows that every power \(\varepsilon^\alpha\) with \(\alpha\in[1/2,1)\) occurs as a sharp vanishing-viscosity rate for some spatially homogeneous Hamiltonian and bounded Lipschitz initial data.

For $m>2$ and nonconstant potentials, homogenization itself accelerates convergence. Indeed, we prove that $O(\e|\log\e|)$ is the sharp order over this class. Through the cell problem, the spatial variation of the potential makes the effective Hamiltonian uniformly convex on bounded momentum sets. In a way, the diffusion process takes advantage of the nonconstant potential through a nonlocal effect to improve $\Hbar$. In particular, the Hessian of $\Hbar$ is positive definite at $p=0$, whereas the Hessian of $H$ vanishes.

For $1<m<2$, the logarithmic order is sharp for both potential classes. The kinetic energy is uniformly convex on bounded momentum sets, and estimates uniform under regularization control the singularity of its Hessian at $p=0$.

Table~\ref{tab:rates} summarizes the sharp orders over the two potential classes.
\vspace{0.5em}
\begin{center}
\begin{minipage}{\linewidth}
\centering
\captionsetup{type=table}

\renewcommand{\arraystretch}{1.5}
\setlength{\tabcolsep}{18pt}

\begin{tabular}{|c|c|c|}
\hline
\textbf{Exponent} & \textbf{Constant $V$} & \textbf{Nonconstant $V$} \\
\hline
$m>2$
& $\e^{m/[2(m-1)]}$
& $\e(1+|\log\e|)$ \\
\hline
$1<m\le2$
& $\e(1+|\log\e|)$
& $\e(1+|\log\e|)$ \\
\hline
\end{tabular}

\caption{Sharp orders of
$\|u^\e-u\|_{L^{\infty}(\R^n\times[0,T])}$.}
\label{tab:rates}

\end{minipage}
\end{center}

\subsection{Main results}

Our first two theorems concern the rate of convergence in the superquadratic regime, $m>2$ in \eqref{eq:setting}. When $V$ is constant, $\chi=0$ and $\Hbar= H = F+V$, so the problem reduces to the usual vanishing viscosity approximation. This implies that the superquadratic kinetic energy retains its degeneracy in the effective equation. However, when $V$ is nonconstant, the elliptic cell problem can change the curvature of the effective Hamiltonian. This distinction determines the difference in the sharp rate between constant and nonconstant potential. 

Theorem~\ref{thm:const_V_super} establishes the sharp convergence rate for Cauchy problem~\eqref{eq:CP} for every $m>2$ and arbitrary globally Lipschitz data. For superquadratic Hamiltonians on the torus, Cirant and Goffi~\cite[Remark~5.2]{CG} obtained an \(O(\varepsilon^\beta)\) bound for \(\beta < (m-1)/(2m-3)\) under Lipschitz and semiconcavity assumptions on the data and source. They left open whether this threshold is optimal. For the unforced power-law equation, Theorem~\ref{thm:const_V_super} establishes the larger and sharp exponent \(m/[2(m-1)]\) for globally Lipschitz initial data. Also, when $m=4$, Qian, Sprekeler, Tran, and Yu~\cite[Example~5]{QSTY} numerically observed the corresponding rate $O(\e^{2/3})$. 

\begin{theorem}\label{thm:const_V_super}
Fix $0<\e<1$ and $m>2$. Let $V\equiv V_0\in\R$. For every globally Lipschitz data $g$ and $t>0$, there exists $C = C(n,m)$ such that the solutions $u^\e$ of \eqref{eq:CP} and $u$ of \eqref{eq:effective} satisfy
\begin{equation}\label{eq:rate_const_V_super}
    \norm{u^\e(\cdot,t)-u(\cdot,t)}_\infty 
    \le C_{n,m}\e^{\frac{m}{2(m-1)}}t^{\frac{m-2}{2(m-1)}}.
\end{equation}
In particular, $C$ is independent of $V_0$ and $\Lip(g)$. For each fixed $t>0$, the order in~\eqref{eq:rate_const_V_super} is optimal over globally Lipschitz data.
\end{theorem}

Note that the estimate~\eqref{eq:rate_const_V_super} gives not only the optimal power of \(\varepsilon\), but also the sharp time scaling \(t^{(m-2)/(2(m-1))}\) for \(\varepsilon \le t \le 4/\varepsilon\).

Next, for every nonconstant potential, the error on fixed time intervals is $O(\varepsilon|\log\varepsilon|)$, despite the degeneracy of $H$ at $p=0$.

\begin{theorem}\label{thm:nonconst_V_super}
Fix $0<\e <1$ and $m>2$. Let $V\in W^{1,\infty}(\T^n)$ be nonconstant. For every globally $K$-Lipschitz data $g$ and $t>0$, there exists $C=C(n,m,V,K)$ such that the solutions $u^\e$ of \eqref{eq:CP} and $u$ of \eqref{eq:effective} satisfy 
\begin{equation}\label{eq:rate_nonconst_V_super}
    \|u^\e(\cdot,t)-u(\cdot,t)\|_\infty
    \le C\e\left[1+\log\left(1+\frac{t}{\e}\right)\right].
\end{equation}
For each fixed $t>0$, the order in~\eqref{eq:rate_nonconst_V_super} is optimal over nonconstant periodic Lipschitz potentials and globally Lipschitz data.
\end{theorem}

An important feature of the superquadratic regime is that the microscopic spatial oscillation accelerates convergence. Although $V$ does not change the curvature of $H$ in the momentum variable, its spatial variation makes $\Hbar$ uniformly convex on bounded momentum sets through the elliptic cell problem. This enhancement of convexity is nonlocal: it arises through the corrector, which depends on the potential throughout the periodic cell. The sharp orders on fixed time intervals are $\varepsilon^{m/[2(m-1)]}$ over the class of constant potentials and $\varepsilon|\log\varepsilon|$ over the class of nonconstant potentials. However, the rate constant in Theorem~\ref{thm:nonconst_V_super} may deteriorate as $V$ approaches a constant, consistently with Theorem~\ref{thm:const_V_super}.

The subquadratic regime, $1<m<2$ in \eqref{eq:setting}, has a different difficulty. The Hessian of kinetic energy is singular at $p=0$. We overcome this difficulty by finding a uniform estimate under regularization and yield the following result.

\begin{theorem}\label{thm:subquadratic}
Fix $0<\e <1$ and $1<m<2$. Let $V\in W^{1,\infty}(\T^n)$, including constant potentials. For every globally $K$-Lipschitz data $g$ and $t>0$, there exists $C=C(n,m,V,K)$ such that the solutions $u^\e$ of \eqref{eq:CP} and $u$ of \eqref{eq:effective} satisfy 
\begin{equation}\label{eq:rate_sub}
    \|u^\e(\cdot,t)-u(\cdot,t)\|_\infty
    \le C\e\left[1+\log\left(1+\frac{t}{\e}\right)\right].
\end{equation}
For each fixed $t>0$, the order in~\eqref{eq:rate_sub} is optimal over each of the two potential classes, constant and nonconstant.
\end{theorem}

In the subquadratic regime, although $D^2H$ is singular at $p=0$, this singularity reflects stronger convexity near the origin.  This is why we expect the same order of convergence as in the uniformly convex case.  

\subsection{History of the problem.}

Lions, Papanicolaou, and Varadhan~\cite{LPV} introduced periodic homogenization of Hamilton--Jacobi equations, and Evans~\cite{Evans89, Evans} further developed it qualitatively using perturbed test function methods. The vanishing viscosity method helped motivate the theory of viscosity solutions introduced by Crandall and Lions~\cite{CL1983}, which accommodates nonsmooth solutions of first-order equations. Vanishing viscosity limits are justified by comparison and stability~\cite{CIL1992, AT}. Horie and Ishii~\cite{HI2003} studied the joint limit of homogenization and vanishing viscosity across different relative scales.

For first-order periodic homogenization with general nonconvex Hamiltonians, Capuzzo-Dolcetta and Ishii~\cite{CI} obtained an $O(\e^{1/3})$ rate. Jang, Sun, Tran, and Yu~\cite{JSTY2026} established sharpness for $n\ge3$ and optimality up to a logarithmic factor for $n=2$, and proved the optimal $O(\sqrt\e)$ rate for $n=1$. For convex Hamiltonians, Tran and Yu~\cite{TY} showed the optimal $O(\e)$ convergence rate.  Other extensions concern slow spatial dependence~\cite{Tu2021, HJ2023}, perforated domains~\cite{HYMT2025, MN2026, HT2025}, periodic dependence on $u^\e/\e$~\cite{MNT2025}, fast-switching systems~\cite{MT2014}, and infinite-dimensional settings~\cite{P2026, P2026convex, DEHZ2026}.

For vanishing viscosity, the classical uniform rate for bounded Lipschitz data is $O(\sqrt\e)$~\cite{CL, EvansAdjoint}. Under suitable convexity and regularity assumptions, the spatial $L^1$ error is $O(\e)$~\cite{LinTadmor, CGM}. Also, for uniformly convex Hamiltonians, an $O(\varepsilon)$ rate is available in an averaged sense~\cite[Theorem~1.47]{TranHJ}. Recently, Chaintron and Daudin proved the sharp $O(\e|\log\e|)$ uniform rate for homogeneous quadratic Hamiltonians~\cite{CDQuadratic}, and extended it to locally uniformly convex Hamiltonians under suitable growth and data regularity assumptions~\cite{CD}. On the torus, Cirant and Goffi~\cite{CG} proved the uniform rate $O(\e|\log\e|)$, away from the terminal time, for homogeneous uniformly convex Hamiltonians with bounded Hessian and Lipschitz data, under suitable source regularity assumptions. For $H(p)=|p|^m/m$, $m>2$, they obtained a uniform $O(\e^\beta)$ rate for every $1/2<\beta<(m-1)/(2m-3)$, assuming Lipschitz and semiconcave data and source. Further extensions concern fully nonlinear equations~\cite{CecchinGoffi2026}, boundary value problems~\cite{HT, DNT, GoffiNeumann}, vanishing discount~\cite{WangZhangDiscount}, and perturbing degenerate diffusion~\cite{Qi}.

For the joint limit involving both homogenization and vanishing viscosity, the behavior depends strongly on the relative scaling. For supercritical viscosity $\varepsilon^\sigma$ with $\sigma>1$, Liu, Wang, and Zhang~\cite{LWZSupercritical2026} proved a sharp $O(\varepsilon^{\min\{\sigma-1,1\}})$ homogenization rate for Tonelli Hamiltonians. At the critical scale considered here, Camilli, Cesaroni, and Marchi~\cite{CCM} obtained an $O(\e^{\alpha/3})$ rate for discounted stationary uniformly elliptic equations convex in the Hessian, with $\alpha$ the effective solution's H\"older exponent; additional coercivity gives $\alpha=1$. For convex Hamiltonians with quadratic growth, Kim and Lee~\cite{KL} proved an $O(\e)$ convergence rate for smooth convex initial data satisfying additional geometric conditions. These conditions ensure that the solution of the effective equation remains smooth and allow higher-order corrector expansions. Qian, Sprekeler, Tran, and Yu~\cite{QSTY} proved the sharp general $O(\sqrt\e)$ uniform rate for bounded Lipschitz data, without convexity of Hamiltonians. For quadratic mechanical Hamiltonians, Liu, Tran, and Yu~\cite{LTY} proved the sharp $O(\e|\log\e|)$ uniform rate. Qin~\cite{Qin} extended this rate for a class of \(C^3\) Hamiltonians with everywhere positive definite momentum Hessians by adding cell correctors to Hopf–Lax profiles and estimating the resulting residual. These hypotheses exclude the nonquadratic power laws studied here, whose momentum Hessians vanish at \(p=0\) for \(m>2\) and are singular there for \(1<m<2\). They also require more spatial regularity than our Lipschitz assumption on \(V\). The comparison arguments in Sections~\ref{sec:nonconst_V_super} and~\ref{sec:subquadratic} use cell correctors to form envelopes of exact solutions to the microscopic equation. In this setting, derivatives up to second order suffice for the residual estimates.

\subsection{Organization of the paper}
In Section~\ref{sec:const_V_super}, we study the superquadratic case with constant potential. We smooth the cost in the Hopf–Lax formula by the heat kernel and use it to construct comparison barriers. The subquadratic growth of the Lagrangian makes the barrier error integrable in time and gives the sharp dependence on \(\varepsilon\) and \(t\), with a constant independent of the initial data’s Lipschitz constant.

In Section~\ref{sec:nonconst_V_super}, we show that a nonconstant potential makes the effective Hamiltonian uniformly convex on bounded momentum sets. Averaging the differentiated cell equation against the invariant density reveals how spatial oscillations restore positive curvature of effective Hamiltonians at \(p=0\). This curvature controls the forward and backward envelopes of exact solutions built from cell correctors and leads to the logarithmic rate.

In Section~\ref{sec:subquadratic}, we regularize the subquadratic kinetic energy to handle its singular Hessian. A one-sided estimate on the corrector’s momentum Hessian gives the upper barrier, and a smooth approximation of the minimum of exact solutions with discretized momenta gives the lower barrier. Both estimates are uniform in the regularization parameter, so the logarithmic bound passes to the original equation for constant and nonconstant potentials.

Section~\ref{sec:examples} proves sharpness in each regime by constructing matching lower bounds with bounded Lipschitz initial data.

\subsection{Enhancement of convergence by homogenization}
To the best of our knowledge, our results provide the first example in the literature showing that periodic homogenization with vanishing viscosity can yield a better convergence rate than the corresponding vanishing viscosity problem without spatial oscillations. This phenomenon is counterintuitive: homogenization involves an additional nonlinear averaging mechanism, which one might expect to introduce extra error and hence slow convergence. Here, however, the microscopic oscillations have an enhancing effect. For $m>2$, the degenerate vanishing-viscosity problem with constant potential has the sharp rate $O(\varepsilon^{m/[2(m-1)]})$, whereas a nonconstant potential with spatial oscillation improves the rate to $O(\varepsilon(1+|\log\varepsilon|))$. The key mechanism is that homogenization enhances the convexity of the effective Hamiltonian through the elliptic cell problem, thereby accelerating convergence.

\section{Constant potentials in the superquadratic regime}
\label{sec:const_V_super}

Assume that $m>2$, $0<\e<1$, $V\equiv V_0$ and $g:\R^n\to\R$ is
globally Lipschitz. The cell problem \eqref{eq:cell} gives $\chi\equiv0$ and $\Hbar=F+V_0$. We may assume $V_0=0$, since adding $V_0t$ to both solutions removes the constant potential without changing their difference.
In this normalization, \eqref{eq:CP} and \eqref{eq:effective} read

\begin{equation}\label{csp:eq:equations}
\left\{
\begin{alignedat}{2}
u_t^\e+F(Du^\e) &= \e\Delta u^\e
  &\quad& \text{in }\R^n\times(0,\infty),\\
u^\e(\cdot,0) &= g
  && \text{on }\R^n,
\end{alignedat}
\right.
\qquad
\left\{
\begin{alignedat}{2}
u_t+F(Du) &= 0
  &\quad& \text{in }\R^n\times(0,\infty),\\
u(\cdot,0) &= g
  && \text{on }\R^n.
\end{alignedat}
\right.
\end{equation}

Set
\[
    K=\Lip(g),\qquad q=\frac{m}{m-1}\in(1,2).
\]

The Legendre transform of $F(p)=|p|^m/m$ is
\[
    L(a)=\sup_{p\in\R^n}\{a\cdot p-F(p)\}=\frac{|a|^q}{q}.
\]

We prove the estimate \eqref{eq:rate_const_V_super} of Theorem~\ref{thm:const_V_super},
\[
 \norm{u^\e(\cdot,t)-u(\cdot,t)}_\infty
 \le C_{n,m}\e^{\frac{m}{2(m-1)}}t^{\frac{m-2}{2(m-1)}},
 \qquad t>0,
\]
with a constant depending only on $n$ and $m$.

We begin with representation formulas for $u$ and $u^\e$. The Hopf--Lax formula for $u$ yields two profiles from which we construct barriers for the viscous equation. The stochastic representation of $u^\e$ gives the growth bound needed to apply the comparison principle of Da Lio and Ley. We use this representation again in Section~\ref{sec:examples} to prove sharpness.

\subsection{Representation formulas and spatial Lipschitz bounds}
\label{csp:subsec:representations}
In the Hopf--Lax formula, a path from $y$ to $x$ incurs the initial cost $g(y)$ and a running cost determined by $L$. For the viscous equation, we start a controlled diffusion at $x$ and evaluate $g$ at its random endpoint. The running cost now depends on the drift of the diffusion.

Let $B$ be a standard $n$-dimensional Brownian motion with its natural filtration. For $t>0$, let $\cA_t$ be the set of progressively measurable $\R^n$-valued controls $\alpha$ such that $\E\int_0^t|\alpha_s|^q\dd s<\infty$. For $\alpha\in\cA_t$, define
\begin{equation}\label{csp:eq:state}
 X_s^{x,\alpha}=x+\int_0^s\alpha_\tau\dd\tau+\sqrt{2\e}\,B_s,
 \qquad 0\le s\le t.
\end{equation}

\begin{prop}[Representation formulas]\label{csp:prop:representation}
For every $x\in\R^n$ and $t>0$,
\begin{align}
 u(x,t)&=\min_{y\in\R^n}
 \left\{g(y)+tL\!\left(\frac{x-y}{t}\right)\right\},
       \label{csp:eq:hopf-lax}\\
 u^\e(x,t)&=\inf_{\alpha\in\cA_t}\E\!\left[
 g(X_t^{x,\alpha})+\int_0^t L(\alpha_s)\dd s\right].
       \label{csp:eq:stochastic-representation}
\end{align}
In particular, for every $T>0$ there exists $C_T$ independent of $\e$ such that
\begin{equation}\label{csp:eq:growth}
 \sup_{0\le t\le T}\Lip\bigl(u^\e(\cdot,t)\bigr)\le K,\qquad
 \sup_{0\le t\le T}|u^\e(x,t)|\le C_T(1+|x|),\quad x\in\R^n.
\end{equation}
\end{prop}

\begin{proof}
For the first-order equation, \eqref{csp:eq:hopf-lax} is the classical
Hopf--Lax formula. See \cite[Chapter~2]{TranHJ} and
\cite[Sections~3.3 and~10.3.4]{EvansBook}.

Although the viscosity solution results cited above are stated for
bounded initial data, the extension to globally Lipschitz data follows
by truncation. Indeed, let $g_N=\max\{-N,\min\{g,N\}\}$.
Since $\Lip(g_N)\le K$, comparison with the competitor $y=x$
shows that every minimizer satisfies
\[
 |x-y|\le (qK)^{1/(q-1)}t.
\]
Thus the Hopf--Lax formulas for $g_N$ and $g$ agree on every compact
subset of $\R^n\times[0,\infty)$ for all sufficiently large $N$.
The conclusion follows by stability and uniqueness of viscosity solutions.

The stochastic representation \eqref{csp:eq:stochastic-representation}
is also classical in stochastic optimal control. See, for instance,
\cite[Theorem~IV.3.1]{FS} for the general verification theorem.
For completeness, we include a proof in our setting, allowing for
possibly unbounded Lipschitz initial data.

For each $\alpha\in\cA_t$, define the expected cost
\[
 J_g(x,t;\alpha)
 =\E\!\left[g(X_t^{x,\alpha})+\int_0^t L(\alpha_s)\dd s\right].
\]
This cost is finite. Indeed, H\"older's inequality gives
$\E\int_0^t|\alpha_s|\dd s<\infty$, so $X_t^{x,\alpha}$ is
integrable by \eqref{csp:eq:state}, and $g$ has at most linear growth.

We first establish the representation for smooth initial data by
showing that every admissible control gives an upper bound for the
solution and then constructing a control that attains equality.

Let $g_\delta$ be a standard mollification of $g$ at scale $\delta>0$. Then $\norm{g_\delta-g}_\infty\le K\delta$ and $\norm{Dg_\delta}_\infty\le K$. Denote the corresponding viscous solution by $v^\delta$. To apply It\^o's formula, we first justify that $v^\delta$ is classical and $|Dv^\delta|\le K$.

Choose $F_*\in C_c^2(\R^n)$ agreeing with $F$ on $|p|\le K+1$. Replacing $F$ by $F_*$ and subtracting $g_\delta$ from the unknown leads to the auxiliary problem
\[
 w_t-\e\Delta w=\e\Delta g_\delta-F_*(Dw+Dg_\delta),
 \qquad w(\cdot,0)=0.
\]
The right-hand side is bounded and globally Lipschitz in $Dw$. Standard semilinear parabolic theory gives a bounded classical solution on every finite time strip. Since $g_\delta$ has bounded derivatives of every positive order, $v=w+g_\delta$ is $C^{2,1}$ up to time zero.

For $h\in\R^n$, the bounded difference $v(x+h,t)-v(x,t)$ solves a linear parabolic equation with drift bounded by $\norm{DF_*}_\infty$. At $t=0$ its absolute value is at most $K|h|$, so the maximum principle gives
\[
 |v(x+h,t)-v(x,t)|\le K|h|,\qquad x,h\in\R^n,\quad t\ge0.
\]
Hence $|Dv|\le K$ and $F_*(Dv)=F(Dv)$. By uniqueness, $v=v^\delta$.

Fix $\alpha\in\cA_t$ and write $X_s=X_s^{x,\alpha}$. At time $s$, we add the cost already incurred to the value of the solution at $X_s$ with time $t-s$ remaining. Set
\[
 M_s=v^\delta(X_s,t-s)+\int_0^s L(\alpha_\tau)\dd\tau,\qquad
 P_s=Dv^\delta(X_s,t-s).
\]
Then $M_0=v^\delta(x,t)$ and $\E M_t=J_{g_\delta}(x,t;\alpha)$. It\^o's formula gives
\[
 \begin{aligned}
 \dd M_s
 &=\bigl[(-v_t^\delta+\e\Delta v^\delta)(X_s,t-s)
         +\alpha_s\cdot P_s+L(\alpha_s)\bigr]\dd s
       +\sqrt{2\e}\,P_s\cdot\dd B_s\\
 &=\bigl[F(P_s)+\alpha_s\cdot P_s+L(\alpha_s)\bigr]\dd s
       +\sqrt{2\e}\,P_s\cdot\dd B_s,
 \end{aligned}
\]
where the second equality follows from the viscous equation. The stochastic integral is a square-integrable martingale because $|P_s|\le K$. Integrating and taking expectations, we find
\begin{equation}\label{csp:eq:verification}
 J_{g_\delta}(x,t;\alpha)-v^\delta(x,t)
 =\E\int_0^t\bigl[F(P_s)+\alpha_s\cdot P_s+L(\alpha_s)\bigr]\dd s.
\end{equation}
Applying Fenchel's inequality to $p$ and $-a$ and using $L(-a)=L(a)$, we have
\[
 F(p)+a\cdot p+L(a)\ge0,\qquad
 \text{with equality if and only if }a=-DF(p).
\]
Thus \eqref{csp:eq:verification} gives $v^\delta(x,t)\le J_{g_\delta}(x,t;\alpha)$ for every $\alpha\in\cA_t$.

The equality condition suggests choosing the drift at each time $s$ to be $-DF(P_s)$. To realize this choice, let $X^*$ solve
\[
 \dd X_s^*=-DF\bigl(Dv^\delta(X_s^*,t-s)\bigr)\dd s
             +\sqrt{2\e}\,\dd B_s,\qquad X_0^*=x.
\]
The drift is locally Lipschitz in space and bounded by $K^{m-1}$, so the equation has a unique strong solution on $[0,t]$. The control
\[
 \alpha_s^*=-DF\bigl(Dv^\delta(X_s^*,t-s)\bigr)
\]
is progressively measurable and bounded, hence admissible. Since
$X^*=X^{x,\alpha^*}$, the integrand in \eqref{csp:eq:verification}
vanishes for this control. Consequently,
\[
 v^\delta(x,t)=J_{g_\delta}(x,t;\alpha^*)
              =\inf_{\alpha\in\cA_t}J_{g_\delta}(x,t;\alpha).
\]

For the original data, comparison as in Appendix~\ref{app:comparison} gives
\[
 \norm{v^\delta(\cdot,t)-u^\e(\cdot,t)}_\infty
 \le \norm{g_\delta-g}_\infty\le K\delta.
\]
Only the terminal cost depends on the data, so
\[
 \sup_{\alpha\in\cA_t}
 |J_{g_\delta}(x,t;\alpha)-J_g(x,t;\alpha)|
 \le\norm{g_\delta-g}_\infty\le K\delta.
\]
The same bound holds for the difference of the infima. Letting $\delta\downarrow0$ proves \eqref{csp:eq:stochastic-representation}.

To prove \eqref{csp:eq:growth}, start two processes at $x$ and $z$ with the same control and Brownian motion. Their running costs agree and $X_t^{x,\alpha}-X_t^{z,\alpha}=x-z$, so
\[
 |J_g(x,t;\alpha)-J_g(z,t;\alpha)|\le K|x-z|.
\]
Taking infima gives $|u^\e(x,t)-u^\e(z,t)|\le K|x-z|$ for all $t>0$. At $t=0$ the estimate holds by hypothesis.

Since $|u^\e(x,t)|\le |u^\e(0,t)|+K|x|$, it suffices to bound $u^\e(0,t)$ uniformly on $[0,T]$. For any admissible control,
\[
 J_g(0,t;\alpha)\ge g(0)-K\sqrt{2\e}\,\E|B_t|
    +\E\int_0^t\bigl(L(\alpha_s)-K|\alpha_s|\bigr)\dd s.
\]
Young's inequality gives $L(a)-K|a|\ge-K^m/m$, and $\E|B_t|\le\sqrt{nt}$. Taking the infimum for the lower bound and testing with the zero control for the upper bound, we obtain
\[
 g(0)-K\sqrt{2n\e t}-\frac{tK^m}{m}
 \le u^\e(0,t)\le g(0)+K\sqrt{2n\e t}. \qedhere
\]
\end{proof}

\subsection{Comparison principle}
\label{csp:subsec:comparison}

Write the cost in \eqref{csp:eq:hopf-lax} as $g(y)+A(x-y,t)$, where
\begin{equation}\label{csp:eq:action}
 A(\xi,t)=tL\!\left(\frac{\xi}{t}\right)
         =\frac{|\xi|^q}{q t^{q-1}},\qquad \xi\in\R^n,\quad t>0.
\end{equation}
The barriers constructed from this action grow like $|x|^q$ at infinity. The comparison theorem of Da Lio and Ley~\cite[Theorem~3.1]{DaLioLey} allows this growth. We state it for the viscous operator
\[
 \Eeps[w]:=w_t+F(D_xw)-\e\Delta_xw.
\]

\begin{theorem}\label{csp:thm:comparison}
Let $T>0$, $m>2$, $q=m/(m-1)$ and $\e>0$. Let $g$ be globally Lipschitz on $\R^n$. Suppose $v,w\in C(\R^n\times[0,T])$ satisfy
\[
 \Eeps[v]\le0\le\Eeps[w]\quad\text{in }\R^n\times(0,T)
\]
in the viscosity sense and $v(\cdot,0)\le g\le w(\cdot,0)$. If
\[
 |v(x,t)|+|w(x,t)|\le C_T(1+|x|^q)
 \qquad\text{on }\R^n\times[0,T]
\]
for some $C_T<\infty$, then $v\le w$ on $\R^n\times[0,T]$.
\end{theorem}

In the notation of~\cite{DaLioLey}, we take $p=q$, $p'=m$, $\sigma=\sqrt{\e}\,I$, $b=0$, $s(x,t)=I$ and $f(x,t,u,z)=F(z)$. The coefficients are constant and $F$ is convex with growth of order $m$. The growth condition on $u^\e$ follows from \eqref{csp:eq:growth}.

\subsection{Proof of the convergence rate}
\label{csp:subsec:mainpf}
Fix a target $(x_0,T)$ with $T>0$ and let $c=u(x_0,T)$. Choose a minimizer $y_*$ in \eqref{csp:eq:hopf-lax} at $(x_0,T)$. Using $y_*$ as a competitor at $(x,t)$ gives
\begin{equation}\label{csp:eq:forward-profile}
 \Phi^+(x,t):=g(y_*)+A(x-y_*,t)\ge u(x,t),\qquad t>0,
\end{equation}
with equality at $(x_0,T)$. For the lower bound, apply the Hopf--Lax formula on the remaining interval $[t,T]$. Taking $x$ as the starting point at time $t$ gives
\[
 c\le u(x,t)+A(x_0-x,T-t),\qquad 0\le t<T.
\]
By the evenness of $A(\cdot,T-t)$,
\begin{equation}\label{csp:eq:backward-profile}
 \Phi^-(x,t):=c-A(x-x_0,T-t)\le u(x,t),\qquad 0\le t<T.
\end{equation}
In particular, $\Phi^-(\cdot,0)\le g$ and $\Phi^-(x_0,t)=c$.

Since $D_\xi^2 A$ is singular at $\xi=0$, we regularize the action
with the heat kernel before applying $\Eeps$ to either profile. Set
\begin{equation}\label{csp:eq:smoothed}
 A^\e(\xi,t)=\int_{\R^n}\Gamma_{\e t}(z)A(\xi+z,t)\dd z,
 \qquad
 \Gamma_\sigma(z)=\frac{e^{-|z|^2/(4\sigma)}}{(4\pi\sigma)^{n/2}}.
\end{equation}
The regularized profiles are
\[
 \Phi_\e^+(x,t)=g(y_*)+A^\e(x-y_*,t),\qquad
 \Phi_\e^-(x,t)=c-A^\e(x-x_0,T-t).
\]
The following lemma proves the PDE residual for the profiles above. 
These bounds allow us to construct a supersolution and a subsolution by adding suitable time-dependent corrections. We prove these estimates in Section~\ref{csp:subsec:heat}.

\begin{lem}\label{csp:lem:heat}
The function $A^\e$ is smooth on $\R^n\times(0,\infty)$. There is a
constant $M=M(n,m)$ such that, for all $\xi\in\R^n$ and $t>0$,
\begin{equation}\label{csp:eq:value-error}
 0\le A^\e(\xi,t)-A(\xi,t)\le M\e^{q/2}t^{1-q/2}.
\end{equation}
For every $x\in\R^n$, the regularized profiles satisfy
\begin{align}
 -M\e^{q/2}t^{-q/2}&\le \Eeps[\Phi_\e^+](x,t)\le0
        &&(t>0),\label{csp:eq:forward-residual}\\
 0&\le \Eeps[\Phi_\e^-](x,t)\le M\e^{q/2}(T-t)^{-q/2}
        &&(0<t<T).\label{csp:eq:backward-residual}
\end{align}
\end{lem}

Using these estimates, we prove Theorem~\ref{thm:const_V_super}
\begin{proof}[Proof of Theorem~\ref{thm:const_V_super}]
We integrate the bounds in Lemma~\ref{csp:lem:heat} to define
\begin{equation}\label{csp:eq:h}
 h(t)=M\e^{q/2}\int_0^t \tau^{-q/2}\dd\tau
     =\frac{M}{1-q/2}\e^{q/2}t^{1-q/2},\qquad t\ge0.
\end{equation}

The integral is finite because $q<2$. For the upper bound we shift
the forward profile by $\delta>0$ to avoid the singularity at $t=0$.
Define
\begin{equation}\label{csp:eq:upper-barrier}
 U_\delta(x,t)=g(y_*)+A^\e(x-y_*,t+\delta)+h(t+\delta)
                  +\frac{\delta K^m}{m}.
\end{equation}
By \eqref{csp:eq:forward-residual},
\[
 \Eeps[U_\delta](x,t)
 =\Eeps[\Phi_\e^+](x,t+\delta)+h'(t+\delta)\ge0.
\]
Young's inequality and $A^\e\ge A$ give
\[
 g(x)-g(y_*)\le K|x-y_*|
 \le A(x-y_*,\delta)+\frac{\delta K^m}{m}
 \le U_\delta(x,0)-g(y_*).
\]
Since $t+\delta\ge\delta$, \eqref{csp:eq:action} and
\eqref{csp:eq:value-error} give $|U_\delta(x,t)|\le
C_{\delta,T}(1+|x|^q)$ for $0\le t\le T$.
Theorem~\ref{csp:thm:comparison} yields $u^\e\le U_\delta$ on
$\R^n\times[0,T]$. Evaluating at $(x_0,T)$, using
\eqref{csp:eq:forward-profile} and letting $\delta\downarrow0$, we obtain
\begin{equation}\label{csp:eq:upper}
 \begin{aligned}
 u^\e(x_0,T)-c
 &\le A^\e(x_0-y_*,T)-A(x_0-y_*,T)+h(T)\\
 &\le M\e^{q/2}T^{1-q/2}+h(T).
 \end{aligned}
\end{equation}

For the lower bound, define
\begin{equation}\label{csp:eq:lower-barrier}
 W(x,t)=c-A^\e(x-x_0,T-t)-h(T)+h(T-t),\qquad 0\le t<T.
\end{equation}
Then $W(\cdot,0)\le\Phi^-(\cdot,0)\le g$, and
\eqref{csp:eq:backward-residual} gives
\[
 \Eeps[W](x,t)=\Eeps[\Phi_\e^-](x,t)-h'(T-t)\le0.
\]
For each $0<\delta<T$, we have $T-t\ge\delta$ on $[0,T-\delta]$.
Thus \eqref{csp:eq:action} and \eqref{csp:eq:value-error} give
$|W(x,t)|\le C_{\delta,T}(1+|x|^q)$ there.
Applying Theorem~\ref{csp:thm:comparison} up to time $T-\delta$ yields
\[
 u^\e(x_0,T-\delta)\ge c-A^\e(0,\delta)-h(T)+h(\delta).
\]
By \eqref{csp:eq:value-error},
$0\le A^\e(0,\delta)\le M\e^{q/2}\delta^{1-q/2}\to0$.
Letting $\delta\downarrow0$ gives
\begin{equation}\label{csp:eq:lower}
 u^\e(x_0,T)-c\ge-h(T).
\end{equation}

Combining \eqref{csp:eq:upper} and \eqref{csp:eq:lower} and taking the
supremum over $x_0$ gives
\begin{equation}\label{csp:eq:rate}
 \norm{u^\e(\cdot,T)-u(\cdot,T)}_\infty
 \le M\left(1+\frac{1}{1-q/2}\right)\e^{q/2}T^{1-q/2}. \qedhere
\end{equation}
\end{proof}

\subsection{Estimates for the regularized action}\label{csp:subsec:heat}

\begin{proof}[Proof of Lemma~\ref{csp:lem:heat}]
For $t>0$, the change of variables $w=\xi+z$ in \eqref{csp:eq:smoothed} gives
\[
 A^\e(\xi,t)=\int_{\R^n}A(w,t)\Gamma_{\e t}(w-\xi)\dd w.
\]
Here $\xi$ is the evaluation point and $w$ is the integration variable.

Set $a_w=w/t$. Differentiating $A(w,t)=tL(a_w)$ and using
$F(DL(a_w))=a_w\cdot DL(a_w)-L(a_w)$, we obtain
\begin{equation}\label{csp:eq:action-pde}
 D_wA(w,t)=DL(a_w),\quad
 A_t(w,t)=L(a_w)-a_w\cdot DL(a_w)=-F(D_wA(w,t)).
\end{equation}
These identities hold at $w=0$ since $DL(0)=0$. Gaussian decay and
the polynomial growth of $A$ and its time derivatives justify
differentiation under the integral to all orders for $t>0$.

Since $D_\xi\Gamma_{\e t}(w-\xi)=-D_w\Gamma_{\e t}(w-\xi)$, integration
by parts yields
\[
 D_\xi A^\e(\xi,t)=\int_{\R^n}D_wA(w,t)\Gamma_{\e t}(w-\xi)\dd w.
\]
The Gaussian has mass one and mean $\xi$. Jensen's inequality for
$A(\cdot,t)$ gives $A^\e(\xi,t)\ge A(\xi,t)$. Applying the same
inequality to $F$ gives
\begin{equation}\label{csp:eq:gap}
 \mathcal J(\xi,t):=\int_{\R^n}F(D_w A(w,t))\Gamma_{\e t}(w-\xi)\dd w
                      -F(D_\xi A^\e(\xi,t))\ge0.
\end{equation}

For the time derivative, the kernel satisfies
\[
 \partial_t\Gamma_{\e t}(w-\xi)
 =\left(-\frac{n}{2t}+\frac{|w-\xi|^2}{4\e t^2}\right)\Gamma_{\e t}(w-\xi)
 =\e\Delta_\xi\Gamma_{\e t}(w-\xi).
\]
The product rule and \eqref{csp:eq:action-pde} therefore give
\[
 \begin{aligned}
 A^\e_t(\xi,t)
 &=\e\Delta_\xi A^\e(\xi,t)
    -\int_{\R^n}F(D_wA(w,t))\Gamma_{\e t}(w-\xi)\dd w\\
 &=\e\Delta_\xi A^\e(\xi,t)-F(D_\xi A^\e(\xi,t))-\mathcal J(\xi,t).
 \end{aligned}
\]
For $\Phi_\e^-$ the two minus signs cancel in the time derivative.
The Laplacian retains the minus sign. Since $F$ is even, we obtain
\begin{equation}\label{csp:eq:residual}
 \begin{aligned}
 \Eeps[\Phi_\e^+](x,t)&=-\mathcal J(x-y_*,t),\\
 \Eeps[\Phi_\e^-](x,t)
 &=(A^\e_t+F(D_\xi A^\e)+\e\Delta_\xi A^\e)(x-x_0,T-t)\\
 &=(2\e\Delta_\xi A^\e-\mathcal J)(x-x_0,T-t).
 \end{aligned}
\end{equation}

We estimate both residuals and the change in the action by proving
\begin{equation}\label{csp:eq:joint}
 0\le\mathcal J+\frac{A^\e-A}{t}
 \le 2\e\Delta_\xi A^\e
 \le M\e^{q/2}t^{-q/2}.
\end{equation}
By \eqref{csp:eq:action-pde}, $a_w=w/t$ attains the supremum defining
$F(D_w A(w,t))$. For the averaged gradient $D_\xi A^\e(\xi,t)$,
we use $a_\xi=\xi/t$ as a fixed competitor. Thus
\[
 \begin{aligned}
 F(D_w A(w,t))&=a_w\cdot D_w A(w,t)-L(a_w),\\
 F(D_\xi A^\e(\xi,t))&\ge a_\xi\cdot D_\xi A^\e(\xi,t)-L(a_\xi).
 \end{aligned}
\]
Since $a_\xi$ is independent of $w$, we can bring it inside the integral
for $D_\xi A^\e$. Averaging the first line and subtracting the second gives
\[
 \begin{aligned}
 \mathcal J(\xi,t)
 &\le\int_{\R^n}(a_w-a_\xi)\cdot D_w A(w,t)\Gamma_{\e t}(w-\xi)\dd w\\
 &\quad-\frac{A^\e(\xi,t)-A(\xi,t)}{t},
 \end{aligned}
\]
where we used $tL(a_w)=A(w,t)$ and $tL(a_\xi)=A(\xi,t)$.
Our choice of $a_\xi$ gives
\[
 (a_w-a_\xi)\Gamma_{\e t}(w-\xi)
 =\frac{w-\xi}{t}\Gamma_{\e t}(w-\xi)
 =2\e D_\xi\Gamma_{\e t}(w-\xi).
\]
Taking the divergence in $\xi$ in the formula for $D_\xi A^\e$ yields
\begin{equation}\label{csp:eq:gaussian-ibp}
 \begin{aligned}
 2\e\Delta_\xi A^\e(\xi,t)
 &=2\e\int_{\R^n}D_\xi\Gamma_{\e t}(w-\xi)\cdot D_w A(w,t)\dd w\\
 &=\frac1t\int_{\R^n}(w-\xi)\cdot D_w A(w,t)\Gamma_{\e t}(w-\xi)\dd w.
 \end{aligned}
\end{equation}
This proves the middle inequality in \eqref{csp:eq:joint} without
differentiating $A$ twice.

For $1<q<2$, the gradient of $L$ satisfies
\begin{equation}\label{csp:eq:holder}
 |DL(a)-DL(b)|\le C_q|a-b|^{q-1},\qquad a,b\in\R^n.
\end{equation}
To see this, set $d=|a-b|>0$. If $|a|\le2d$, then $|b|\le3d$
and the estimate follows from $|DL(a)|=|a|^{q-1}$. Otherwise
$|v|\ge d$ along the segment from $a$ to $b$. There,
\[
 D^2L(v)=|v|^{q-2}
 \left(I+(q-2)\frac{v\otimes v}{|v|^2}\right),
 \qquad \norm{D^2L(v)}_{\mathrm{op}}\le |v|^{q-2}\le d^{q-2}.
\]
Integrating along the segment proves \eqref{csp:eq:holder}.

The mean of $w-\xi$ under the Gaussian in
\eqref{csp:eq:gaussian-ibp} is zero. We can therefore subtract the
constant vector $D_\xi A(\xi,t)$ from $D_w A(w,t)$ in that integral.
By \eqref{csp:eq:action-pde} and \eqref{csp:eq:holder},
\[
 |D_w A(w,t)-D_\xi A(\xi,t)|
 =|DL(a_w)-DL(a_\xi)|
 \le C_q t^{1-q}|w-\xi|^{q-1}.
\]
Using this estimate and scaling $w-\xi=\sqrt{\e t}\,z$, we obtain
\[
 \begin{aligned}
 2\e\Delta_\xi A^\e(\xi,t)
 &\le C_q t^{-q}\int_{\R^n}|w-\xi|^q\Gamma_{\e t}(w-\xi)\dd w\\
 &=C_q t^{-q}(\e t)^{q/2}\int_{\R^n}|z|^q\Gamma_1(z)\dd z
 \le M\e^{q/2}t^{-q/2}.
 \end{aligned}
\]
By \eqref{csp:eq:joint}, each of $(A^\e-A)/t$, $\mathcal J$ and
$2\e\Delta_\xi A^\e-\mathcal J$ lies between $0$ and $M\e^{q/2}t^{-q/2}$.
Together with \eqref{csp:eq:residual}, this proves the lemma.
\end{proof}
In Appendix A, we also provide an alternative proof
of the upper bound in this superquadratic regime with constant potential, based on the stochastic representation formula of $u^\epsilon$
and a regularized Brownian bridge construction.

\section{Nonconstant potentials in the superquadratic regime}\label{sec:nonconst_V_super}

Throughout this section, $m>2$, $V\in W^{1,\infty}(\T^n)$ is nonconstant, and $g:\R^n\to\R$ is globally $K$-Lipschitz. The proof of Theorem~\ref{thm:nonconst_V_super} proceeds in three steps. First, we use the correctors to construct a family of exact solutions of the equation in \eqref{eq:CP} and define two envelopes by maximizing and minimizing over the momentum. Assuming suitable bounds on the PDE residuals of these envelopes, we construct supersolutions and subsolutions that yield the desired upper and lower error bounds. Next, we prove that $\Hbar$ is uniformly convex on bounded momentum sets. Finally, we use this convexity and the regularity of the correctors to establish the residual estimates assumed in the first step.

By Proposition~\ref{app:prop:corrector-regularity}, for every finite $r>n$ we have
\begin{equation}\label{nc:eq:regularity}
    p\longmapsto\bigl(\chi(\cdot,p),\Hbar(p)\bigr) \in C^2\bigl(\R^n;W^{2,r}(\T^n)\times\R\bigr),
    \qquad \chi\in C^2(\T^n\times\R^n).
\end{equation}
In particular, all joint derivatives of $\chi$ of order at most two are bounded on compact momentum sets. The statement in~\eqref{nc:eq:regularity} also justifies twice differentiating the cell equation~\eqref{eq:cell} in momentum as an identity in $L^r(\T^n)$.

\subsection{Proof of Theorem~\ref{thm:nonconst_V_super}}
\label{nc:subsec:rate}

For a smooth function $w(x,s): \R^n \times [0,\infty) \to \R$, define its PDE residual by
\begin{equation}\label{nc:eq:residual}
    \mathcal E_\e[w] :=w_s+F(D_xw)+V(x/\e)-\e\Delta_xw.
\end{equation}

For every fixed momentum $p$, 
\[
    p\cdot x-s\Hbar(p)+\e\chi(x/\e,p)
\]
is an exact solution of $\mathcal E_\e[w]=0$, up to additive constants. 

The residual estimates for the envelopes introduced below rely on a uniform positive lower bound for $D^2\Hbar$ on bounded momentum sets. We record this convexity property in the following proposition and prove it in Section~\ref{nc:subsec:convexity}.

\begin{prop}
\label{nc:prop:convexity}
The Hessian $D^2\Hbar(p)$ is positive definite for every $p\in\R^n$. Consequently, for every $R>0$ there is $\kappa=\kappa(n,m,V,R)>0$ such that
\begin{equation}\label{nc:eq:uniformconvexity}
    e^TD^2\Hbar(p)e\ge\kappa|e|^2,
    \qquad p\in [-R,R]^n,\ e\in\R^n.
\end{equation}
\end{prop}

Fix $R>K$, and set $P_R=[-R,R]^n$. Define
\begin{equation}\label{nc:eq:constants}
\begin{aligned}
    M&=\max_{\T^n\times P_R} \norm{D^2_{pp}\chi}_{\mathrm{op}},
    &N&=\max_{\T^n\times P_R}\norm{I+D_yD_p\chi}_F^2,\\
    d_0&=1+\frac{2M}{\kappa},
    &C_1&=\frac{2N}{\kappa},
    \qquad \delta=d_0\e.
 \end{aligned}
\end{equation}
Here $\norm{\cdot}_{\mathrm{op}}$ and $\norm{\cdot}_F$ denote the operator and Frobenius matrix norms, respectively.

For a base point $z_0\in\R^n$, define the forward envelope
\begin{equation}\label{nc:eq:Splus}
    S^+_{z_0}(x,s) =\max_{p\in P_R} \left\{p\cdot(x-z_0)-(s+\delta)\Hbar(p) +\e\chi(x/\e,p)\right\},
\end{equation}
on $s \ge 0$. For a target point $(x_0,T)\in\R^n\times(0,\infty)$, define the backward envelope
\begin{equation}\label{nc:eq:Sminus}
    S^-_{x_0,T}(x,s) =\min_{p\in P_R}
    \left\{p\cdot(x-x_0)+(T-s+\delta)\Hbar(p)+\e\chi(x/\e,p)\right\},
\end{equation}
on $0\le s\le T$.

The following proposition bounds the PDE residuals of the two envelopes~\eqref{nc:eq:Splus}--\eqref{nc:eq:Sminus}. These bounds allow us to construct a supersolution from the forward envelope and a subsolution from the backward envelope by adding suitable time-dependent corrections. We prove these estimates in Section~\ref{nc:subsec:estimates}.

\begin{prop}\label{nc:prop:envelopes}
With the constants in \eqref{nc:eq:constants}, the envelopes \eqref{nc:eq:Splus}--\eqref{nc:eq:Sminus} belong locally to $C^{1,1}$ in space and time, for each fixed $\e>0$. They satisfy
\begin{align}
     -\frac{C_1\e}{s+\delta} &\le\mathcal E_\e[S^+_{z_0}]\le0
     &&\text{in }\R^n\times(0,\infty),\label{nc:eq:plusestimate}\\
     0&\le\mathcal E_\e[S^-_{x_0,T}]\le\frac{C_1\e}{T-s+\delta}
     &&\text{in }\R^n\times(0,T),\label{nc:eq:minusestimate}
\end{align}
in the viscosity sense.
\end{prop}

To compare the envelopes with the effective solution $u$, we need a Hopf--Lax representation using the same bounded momentum set $P_R$. The following lemma shows that restricting the momentum to $P_R$ does not change the value of the Hopf--Lax minimization when $R>K$. This is Lemma~\ref{app:lem:general-truncation} with $h=\Hbar$. Proposition~\ref{nc:prop:convexity} gives strict convexity, and evaluating~\eqref{eq:cell} at a maximum of the corrector gives $\Hbar(p)\ge F(p)+\min_{\T^n}V$, hence superlinearity.

\begin{lem}
\label{nc:lem:truncation}
Let
\begin{equation*}\label{nc:eq:duals}
    \Lbar(q)=\sup_{p\in\R^n}\{p\cdot q-\Hbar(p)\},
    \qquad \Lbar_R(q)=\max_{p\in P_R}\{p\cdot q-\Hbar(p)\}.
\end{equation*}
For every $R>K$, $x\in\R^n$, and $t>0$,
\begin{equation}\label{nc:eq:truncatedHL}
    u(x,t)
    =\min_{z\in\R^n}\left\{g(z)+t\Lbar\left(\frac{x-z}{t}\right)\right\}
    =\min_{z\in\R^n} \left\{g(z)+t\Lbar_R\left(\frac{x-z}{t}\right)\right\}.
\end{equation}
If $z$ minimizes the truncated Hopf--Lax expression and $p$ maximizes the definition of $\Lbar_R((x-z)/t)$, then $|p| \le K$.
\end{lem}

We now combine the envelope estimates in Proposition~\ref{nc:prop:envelopes} with the truncated Hopf--Lax formula in Lemma~\ref{nc:lem:truncation} to prove Theorem~\ref{thm:nonconst_V_super}.

\begin{proof}[Proof of Theorem~\ref{thm:nonconst_V_super}]
Choose $R=K+1$ and use \eqref{nc:eq:constants}. Set
\begin{equation*}\label{nc:eq:C0}
    M_H=\max_{P_R}|\Hbar|,\qquad
    M_\chi=\max_{\T^n\times P_R}|\chi|,\qquad
    C_0=d_0M_H+M_\chi.
\end{equation*}
\smallskip\noindent
\emph{Upper bound.}
For $z_0\in\R^n$, define, for $s\ge0$,
\begin{equation}\label{nc:eq:upperbarrier}
    U_{z_0}(x,s)=g(z_0)+S^+_{z_0}(x,s)+C_0\e +C_1\e\log\frac{s+\delta}{\delta}.
\end{equation}
The logarithmic correction in \((3.12)\) compensates for the residual error in Proposition~\ref{nc:prop:envelopes}. Since
\[
\frac{d}{ds}\left(C_1\varepsilon\log\frac{s+\delta}{\delta}\right)
=\frac{C_1\varepsilon}{s+\delta},
\]
\eqref{nc:eq:plusestimate} implies that $\mathcal E_\e[U_{z_0}]\ge0$ in the viscosity sense. 

At $s=0$, choose $p=K(x-z_0)/|x-z_0|$ when $x\ne z_0$ and $p=0$ otherwise. In either case, $p\in P_R$ and
\[
    S^+_{z_0}(x,0)\ge K|x-z_0|-\delta M_H-\e M_\chi =K|x-z_0|-C_0\e.
\]
Consequently,
\[
    U_{z_0}(x,0)\ge g(z_0)+K|x-z_0|\ge g(x).
\]
Comparison gives $u^\e\le U_{z_0}$.

For every $t>0$, the definition of $\Lbar$ yields
\begin{equation}\label{nc:eq:plusdualbound}
    S^+_{z_0}(x,t) \le \max_{p\in P_R}
    \{p\cdot(x-z_0)-t\Hbar(p)\}+C_0\e 
    \le t\Lbar\left(\frac{x-z_0}{t}\right)+C_0\e.
\end{equation}
Taking the infimum over $z_0$ in~\eqref{nc:eq:upperbarrier} and using \eqref{nc:eq:truncatedHL}, we obtain
\begin{equation}\label{nc:eq:upperrate}
    u^\e(x,t)-u(x,t) \le 2C_0\e+C_1\e\log\left(1+\frac{t}{\delta}\right).
\end{equation}

\smallskip\noindent
\emph{Lower bound.}
Fix a target $(x_0,T)$ and define, for $0\le s\le T$,
\begin{equation*}\label{nc:eq:lowerbarrier}
    W(x,s)=u(x_0,T)+S^-_{x_0,T}(x,s)-C_0\e-C_1\e\log\frac{T+\delta}{T-s+\delta}.
\end{equation*}
By \eqref{nc:eq:minusestimate}, $\mathcal E_\e[W]\le0$ in the viscosity sense.

At $s=0$, 
\begin{equation*}\label{nc:eq:minusinitial}
    S^-_{x_0,T}(x,0) \le \min_{p\in P_R} \{p\cdot(x-x_0)+T\Hbar(p)\}+C_0\e =-T \Lbar_R\left(\frac{x_0-x}{T}\right)+C_0\e.
\end{equation*}
Lemma~\ref{nc:lem:truncation} implies, for every $x$,
\[
    u(x_0,T)-T \Lbar_R\left(\frac{x_0-x}{T}\right)\le g(x).
\]
Thus, $W(x,0)\le g(x)$ and hence comparison yields $W\le u^\e$. At the target point,
\[
    S^-_{x_0,T}(x_0,T)
    =\min_{p\in P_R}\{\delta\Hbar(p)+\e\chi(x_0/\e,p)\}
    \ge-C_0\e.
\]
Evaluating the comparison there gives
\begin{equation}\label{nc:eq:lowerrate}
    u^\e(x_0,T)-u(x_0,T)
    \ge-2C_0\e-C_1\e\log\left(1+\frac{T}{\delta}\right).
\end{equation}

Since $\delta=d_0\e\ge\e$, combining \eqref{nc:eq:upperrate} and \eqref{nc:eq:lowerrate} gives
\[
    \norm{u^\e(\cdot,t)-u(\cdot,t)}_\infty
    \le C\e\left[1+\log\left(1+\frac{t}{\e}\right)\right],
    \qquad C=C(n,m,V,K).
\]
This proves Theorem~\ref{thm:nonconst_V_super}.
\end{proof}

\subsection{Uniform convexity of the effective Hamiltonian}\label{nc:subsec:convexity}

We now justify the uniform convexity of $\Hbar$ used in the preceding argument. Although $D^2F(0)=0$, we show that the nonconstant potential makes $D^2\Hbar(p)$ positive definite at every momentum. We differentiate the cell equation in momentum and integrate against the invariant density of the linearized operator. This gives a nonnegative expression for each directional second derivative of $\Hbar$, and the nonconstancy of $V$ rules out zero curvature in any nonzero direction. Uniform convexity on bounded momentum sets then follows by continuity and compactness.

\begin{proof}[Proof of Proposition~\ref{nc:prop:convexity}]

Fix $p\in\R^n$, and write
\[
    q(y)=p+D_y\chi(y,p),\qquad
    b_p(y)=DF(q(y)),\qquad
    L_p=-\Delta_y+b_p\cdot D_y.
\]
By \eqref{nc:eq:regularity}, $b_p\in C^1(\T^n)$.

The uniformly elliptic operator $-L_p$ on the connected compact torus has a unique normalized invariant density $\rho_p$, which is continuous and strictly positive and satisfies
\begin{equation}\label{nc:eq:density}
    \Delta_y\rho_p+\diver_y(b_p\rho_p)=0,
    \qquad \int_{\T^n}\rho_p\dd y=1.
\end{equation}See Lemma~\ref{app:lem:invariant-density}. In particular, integration by parts gives
\begin{equation}\label{nc:eq:adjointidentity}
    \int_{\T^n}(L_pv)\rho_p\dd y=0,
    \qquad v\in W^{2,r}(\T^n),\ r>n.
\end{equation}

Let $e\in\R^n$, and use $\partial_e$ for differentiation in momentum in direction $e$. Set
\[
    a=\partial_e\chi(\cdot,p),\qquad
    c=\partial_{ee}\chi(\cdot,p),\qquad
    r_e=e+D_ya.
\]
Differentiating the cell equation~\eqref{eq:cell} once and twice gives
\begin{align}
    -\Delta_ya+b_p\cdot r_e&=\partial_e\Hbar(p), \label{nc:eq:firstcell}\\
    L_pc+r_e^TD^2F(q)r_e&=e^TD^2\Hbar(p)e. \label{nc:eq:secondcell}
\end{align}
Integrating \eqref{nc:eq:secondcell} against $\rho_p$ and using \eqref{nc:eq:adjointidentity}, we obtain
\begin{equation}\label{nc:eq:Hessianidentity}
    e^TD^2\Hbar(p)e =\int_{\T^n}r_e^TD^2F(q)r_e\,\rho_p\dd y\ge0.
\end{equation}
Here, for $q\ne0$,
\begin{equation*}\label{nc:eq:powerHessian}
    D^2F(q)=|q|^{m-2}I+(m-2)|q|^{m-4}q\otimes q,
    \qquad D^2F(0)=0.
\end{equation*}
Thus $D^2F(q)$ is positive definite whenever $q\ne0$.

Suppose $e^T D^2\Hbar(p)e = 0$ in \eqref{nc:eq:Hessianidentity}. Since the integrand is continuous and nonnegative and $\rho_p>0$, equality implies,
\begin{equation}\label{nc:eq:revanishes}
    r_e=0\quad\text{on} \quad \Omega_p:=\{y\in\T^n:q(y)\ne0\}.
\end{equation}
The set $\Omega_p$ is nonempty. Otherwise $q\equiv0$; integration over the torus gives $p=0$, then $D_y\chi=0$, and the cell equation forces $V$ to be constant.

Since $r_e=0$ on $\Omega_p$ and $b_p=0$ on $\Omega_p^c$,  \eqref{nc:eq:firstcell} reduces to
\[
    -\Delta_ya=\partial_e\Hbar(p)\quad\text{on }\T^n.
\]
Integration gives $\partial_e\Hbar(p)=0$, and periodic harmonicity makes $a$ constant. Thus $r_e=e$ everywhere. As $\Omega_p$ is nonempty, \eqref{nc:eq:revanishes} now implies $e=0$. 

Since $D^2 \Hbar$ is continuous, the function
\[
    (p,e) \longmapsto e^T D^2\Hbar(p) e
\]
has a positive minimum on the compact set $P_R\times \mathbb S^{n-1}$. Denoting this minimum by $\kappa$ proves \eqref{nc:eq:uniformconvexity}.
\end{proof}

\begin{rem}
The constant $\kappa$ in \eqref{nc:eq:uniformconvexity} may deteriorate as $V$ approaches a constant. Indeed, for a constant potential, the normalized corrector is zero and $\Hbar=F+V$, whose Hessian vanishes at $p=0$.
\end{rem}

\begin{rem}\label{rem:quadratic-envelope}
The same argument yields the upper bound~\eqref{eq:rate_nonconst_V_super} at $m=2$ for every $V\in W^{1,\infty}(\T^n)$, including constant potentials. Indeed, Proposition~\ref{app:prop:corrector-regularity} applies to the quadratic kinetic energy, and $D^2F=I$ in~\eqref{nc:eq:Hessianidentity} gives
\[
    e^TD^2\Hbar(p)e
    =\int_{\T^n}|e+D_y\partial_e\chi|^2\rho_p\dd y
    \ge \bigl(\min_{\T^n}\rho_p\bigr)|e|^2,
\]
where the inequality uses periodicity of $\partial_e\chi$. This is positive for $e\ne0$. Continuity and compactness give~\eqref{nc:eq:uniformconvexity}, so the envelope comparison proves the claimed bound for every globally Lipschitz data in the normalization of~\eqref{eq:CP}.
\end{rem}

\subsection{Regularity and residual estimates for the envelopes}
\label{nc:subsec:estimates}

We use the constants in  \eqref{nc:eq:constants}. Fix a base point $z_0$ and a target point $(x_0,T)$, and write the profiles defining the envelopes as
\[
\begin{aligned}
    J^+(x,s,p)
    &=p\cdot(x-z_0)-(s+\delta)\Hbar(p)+\e\chi(x/\e,p),\\
    J^-(x,s,p)
    &=p\cdot(x-x_0)+(T-s+\delta)\Hbar(p)+\e\chi(x/\e,p).
\end{aligned}
\]
For readability, we often suppress the fixed base and target points and write
\[
    S^+=\max_{p\in P_R}J^+,
    \qquad S^-=\min_{p\in P_R}J^-.
\]

The choice $\delta=d_0\e$ ensures that $J^+$ is strongly concave and $J^-$ is strongly convex in $p$ on $P_R$, even at the time endpoints. Indeed, the added curvature $\delta D^2\Hbar$ controls the perturbation $\e D^2_{pp}\chi$. We first prove that the optimizing momenta are unique and locally Lipschitz. This allows us to differentiate the envelopes and estimate their PDE residuals.

\begin{lem}
\label{nc:lem:optimizers}
For each fixed $\e>0$, base point $z_0\in\R^n$, and target point $(x_0,T)\in\R^n\times(0,\infty)$, the maximum defining $S^+_{z_0}(x,s)$ is attained at a unique momentum $p^+(x,s)\in P_R$, and the minimum defining $S^-_{x_0,T}(x,s)$ is attained at a unique momentum $p^-(x,s)\in P_R$. The maps
\[
 p^+:\R^n\times[0,\infty)\longrightarrow P_R,\qquad
 p^-:\R^n\times[0,T]\longrightarrow P_R
\]
are locally Lipschitz. Their Lipschitz constants may depend on $\e$.
\end{lem}

\begin{proof}
Since $J^\pm(x,s,p)$ are continuous in $p$ and $P_R$ is compact, both optima are attained. We now prove uniqueness and Lipschitz continuity.

By the choice of $\delta=d_0\e$, we have
\begin{align}
    A_+&:=-D^2_{pp}J^+
    =(s+\delta)D^2\Hbar-\e D^2_{pp}\chi
    \ge\frac{\kappa(s+\delta)}2 I,\label{nc:eq:Aplus}\\
    A_-&:=D^2_{pp}J^-
    =(T-s+\delta)D^2\Hbar+\e D^2_{pp}\chi
    \ge\frac{\kappa(T-s+\delta)}2 I.\label{nc:eq:Aminus}
\end{align}
Indeed, $D^2\Hbar\ge\kappa I$, $\norm{D^2_{pp}\chi}_{\mathrm{op}}\le M$, and $d_0\kappa\ge2M$. Hence $J^+$ is strongly concave and $J^-$ is strongly convex on the compact convex cube $P_R$. Their respective optimizers are therefore unique.

\smallskip\noindent
\emph{Lipschitz continuity of the optimizers.}
We consider both problems as minimizations by setting $\Phi_+=-J^+$ and $\Phi_-=J^-$. The preceding Hessian bounds give
\[
    D^2_{pp}\Phi_\pm\ge\mu I,\qquad \mu=\frac{\kappa\delta}{2}>0.
\]
Fix $p\in P_R$ and write the momentum gradients of $\Phi_\pm$ explicitly:

\begin{align}
    D_p\Phi_+(x,s,p)
    &=-(x-z_0)+(s+\delta)D\Hbar(p)-\e D_p\chi(x/\e,p), \label{nc:eq:DpPhi+}\\
    D_p\Phi_-(x,s,p)
    &=(x-x_0)+(T-s+\delta)D\Hbar(p)+\e D_p\chi(x/\e,p). \label{nc:eq:DpPhi-}
\end{align}

Differentiating with respect to space and time, with $p$ fixed, gives
\[
\begin{aligned}
    D_{x}D_{p}\Phi_+
    &=-I-D_yD_p\chi(x/\e,p),
    &\partial_sD_p\Phi_+&=D\Hbar(p),\\
    D_{x}D_{p}\Phi_-
    &=I+D_yD_p\chi(x/\e,p),
    &\partial_sD_p\Phi_-&=-D\Hbar(p).
\end{aligned}
\]

Set
\[
    L_x=\max_{\T^n\times P_R}\norm{I+D_yD_p\chi}_{\mathrm{op}},
    \qquad L_s=\max_{P_R}|D\Hbar|.
\]
Both constants are finite by the corrector regularity~\eqref{nc:eq:regularity} and compactness, and are independent of $\e$. Let $\theta,\eta$ denote the corresponding space-time variables. We obtain
\[
    |D_p\Phi_\pm(\theta,p)-D_p\Phi_\pm(\eta,p)| \le\sqrt{L_x^2+L_s^2}\,|\theta-\eta|.
\]

Let $p^\pm (\theta)$ minimize $\Phi_\pm(\theta,\cdot)$ over $P_R$. Write $\Phi = \Phi_\pm$, $p=p^\pm(\theta)$ and $q=p^\pm(\eta)$. Constrained minimality gives 
\[
    D_p\Phi(\theta,p)\cdot (q-p) \ge 0, \qquad D_p\Phi(\eta,q)\cdot (p-q) \ge 0.
\]
Combining these with strong convexity yields
\[
    \Phi(\theta,q)-\Phi(\theta,p)\ge\frac{\mu}{2}|p-q|^2,\qquad
    \Phi(\eta,p)-\Phi(\eta,q)\ge\frac{\mu}{2}|p-q|^2.
\]
Adding the two inequalities yields
\[
    \mu|p-q|^2 
    \le [\Phi(\theta,q)-\Phi(\eta,q)] -[\Phi(\theta,p)-\Phi(\eta,p)]
    \le L|\theta-\eta|\,|p-q|,
\]
where $L = \sqrt{L_{x}^2 + L_s^2}$. Consequently,
\[
    |p^\pm(\theta)-p^\pm(\eta)| \le \frac{2L}{\kappa\delta}|\theta-\eta|.
\]
This proves the claimed Lipschitz regularity for both $p^+$ and $p^-$.
\end{proof}

We use the Lipschitz continuity of $p^\pm$ to identify the first derivatives of $S^\pm$.

\begin{lem}
\label{nc:lem:envelope-regularity}
For fixed $\e>0$, the envelopes $S^+_{z_0}$ and $S^-_{x_0,T}$ belong locally to $C^{1,1}$. At their respective optimizers from Lemma~\ref{nc:lem:optimizers}, their first derivatives satisfy
\begin{align}
    (S^+_{z_0})_s&=-\Hbar(p^+),&
    D_xS^+_{z_0} &=p^++D_y\chi(x/\e,p^+),\label{nc:eq:plusfirst}\\
    (S^-_{x_0,T})_s&=-\Hbar(p^-),&
    D_xS^-_{x_0,T}&= p^-+ D_y\chi(x/\e,p^-).\label{nc:eq:minusfirst}
\end{align}
These identities hold also when the optimizing momentum belongs to $\partial P_R$.
\end{lem}

\begin{proof}
Suppose that $p^\pm=p^\pm(x,s)$ is interior to $P_R$. We have
\[
    D_pJ^\pm(x,s,p^\pm)=0.
\]
Since $A_\pm$ is positive definite, the implicit function theorem implies that $p^\pm$ is continuously differentiable in a neighborhood of $(x,s)$. Thus
\begin{equation}\label{nc:eq:DxSpm}
 D_xS^\pm
 =D_xJ^\pm(x,s,p^\pm)+(D_xp^\pm)^T D_pJ^\pm(x,s,p^\pm) =p^\pm +D_y\chi(x/\e,p^\pm).
\end{equation}
The term containing $D_xp^\pm$ vanishes because $D_pJ^\pm=0$.

Similarly, differentiation in time gives
\begin{equation}\label{nc:eq:DsSpm}
 (S^\pm)_s
 =\partial_sJ^\pm(x,s,p^\pm) +D_pJ^\pm(x,s,p^\pm)\cdot\partial_sp^\pm 
 =-\Hbar(p^\pm).
\end{equation}
This proves \eqref{nc:eq:plusfirst}--\eqref{nc:eq:minusfirst} at interior optimizers.

When $p^\pm$ lies on $\partial P_R$, we cannot assume $D_pJ^\pm (x,s,p^\pm)=0$ in \eqref{nc:eq:DxSpm} and \eqref{nc:eq:DsSpm}. However, since $p^\pm$ are locally Lipschitz, they are differentiable almost everywhere in space and time. At any such point, if $|p_i^\pm|<R$, optimality gives $\partial_{p_i}J^\pm=0$ as in the preceding argument. If $p_i^\pm=R$ or $=-R$, that coordinate has a local maximum or minimum, respectively, because $p_i^\pm$ takes values in $[-R,R]$. Therefore, every space and time derivative of $p_i^\pm$ vanishes there. In either case, 
\[
    D_pJ^\pm(x,s,p^\pm)\cdot\partial_sp^\pm  = 0,\qquad (D_xp^\pm)^T D_pJ^\pm(x,s,p^\pm) = 0.
\]
This proves \eqref{nc:eq:plusfirst}--\eqref{nc:eq:minusfirst} almost everywhere.

Finally, $S^\pm$ are locally Lipschitz, so the identities \eqref{nc:eq:plusfirst}--\eqref{nc:eq:minusfirst}, established almost everywhere, identify their weak first derivatives. Since the right-hand sides of \eqref{nc:eq:plusfirst}--\eqref{nc:eq:minusfirst} are locally Lipschitz, a standard mollification argument gives $S^\pm\in C^{1,1}_{\mathrm{loc}}$, and the identities hold everywhere. Regularity at the time endpoints is understood up to the boundary, with one-sided time derivatives.
\end{proof}

Using these derivative formulas, we estimate the PDE residuals of $S^\pm$.

\begin{proof}[Proof of Proposition~\ref{nc:prop:envelopes}]
Set
\[
    \tau^+ = s + \delta, \qquad \tau^- = T-s+\delta,
\]
and define
\begin{equation*}\label{nc:eq:B}
    B(y,p)=I+D_yD_p\chi(y,p),
    \qquad B_{ij} = \del_{ij} + \chi_{y_ip_j}.
\end{equation*}

When $p^\pm$ is interior to $P_R$, differentiating $D_p J^\pm (x,s,p^\pm(x,s)) = 0$ with respect to $x$ gives
\begin{equation}\label{nc:eq:Dpplus}
    B^T \mp A_\pm D_xp^\pm = 0,\qquad D_xp^\pm= \pm A_\pm ^{-1}B^T,\qquad (D_xp^\pm)_{ij} = \partial_{x_j}p_i^\pm.
\end{equation}
See \eqref{nc:eq:DpPhi+}--\eqref{nc:eq:DpPhi-} for the computation. All matrices in \eqref{nc:eq:Dpplus} and in the following calculation are evaluated at $(x/\e,p^\pm(x,s))$, unless otherwise indicated. 

Using \eqref{nc:eq:plusfirst}--\eqref{nc:eq:minusfirst} and differentiating once more in $x$ gives
\begin{equation*}\label{nc:eq:Hessianplus}
    D_x^2S^\pm =\e^{-1}D_y^2\chi+B D_xp^\pm
    =\e^{-1}D_y^2\chi \pm BA_\pm^{-1}B^T.
\end{equation*}
Therefore, the cell equation~\eqref{eq:cell} cancels the fixed-momentum terms:
\begin{align}
    \mathcal E_\e[S^\pm]
    &=-\Hbar(p^\pm)+F(p^\pm +D_y\chi)+V(x/\e)-\Delta_y\chi \mp \e\tr(BA_\pm ^{-1}B^T)\notag\\
    &= \mp \e \tr(BA_\pm ^{-1}B^T).\label{nc:eq:residualplus}
\end{align}
By \eqref{nc:eq:Aplus}--\eqref{nc:eq:Aminus}, $0<A_\pm ^{-1}\le2(\kappa\tau^\pm)^{-1}I$. Hence
\begin{equation*}\label{nc:eq:tracebound}
    0\le\tr(BA_\pm ^{-1}B^T)
    \le\frac{2}{\kappa\tau^\pm}\norm B_F^2
    \le\frac{C_1}{\tau^\pm},
\end{equation*}
which proves \eqref{nc:eq:plusestimate}--\eqref{nc:eq:minusestimate} at interior optima.

We next consider the case when $p = p^\pm(x,s)$ is on the boundary of $P_R$. By Lemma~\ref{nc:lem:optimizers}, $p^\pm$ is differentiable almost everywhere. At any such point where $p_i^\pm=R$ or $-R$, all derivatives of that coordinate vanish as in the proof of Lemma~\ref{nc:lem:envelope-regularity}. For either sign, let
\[
    \mathcal O =\{i:|p_i^\pm|<R\}
\]
be the set of free coordinates. For $i\in \mathcal O$, continuity ensures that this coordinate remains interior in a neighborhood, and hence $\partial_{p_i}J^\pm=0$ throughout that neighborhood. Differentiating these equations at the point and using the zero derivatives of $p^\pm$ in coordinates $\mathcal O^c$ yields
\begin{equation}\label{nc:eq:freeplus}
    (D_xp^\pm)_{\mathcal O}=\pm ((A_\pm)_{\mathcal O\mathcal O})^{-1}B_{\mathcal O}^T,
    \quad D_x^2S^\pm
    =\e^{-1}D_y^2\chi \pm B_{\mathcal O}((A_\pm)_{\mathcal O\mathcal O})^{-1}B_{\mathcal O}^T.
\end{equation}
Here $(A_\pm)_{\mathcal O\mathcal O}$ is the principal submatrix on the coordinates in $\mathcal O$, $B_{\mathcal O}$ consists of the corresponding columns of $B$, and $(D_xp^\pm)_{\mathcal O}$ consists of the corresponding rows of $D_xp^\pm$. When $\mathcal O$ is empty, the correction matrix is defined to be zero.

Every principal submatrix satisfies $(A_\pm)_{\mathcal O\mathcal O}\ge\kappa\tau^\pm I/2$, and $\norm{B_{\mathcal O}}_F\le\norm B_F$. Thus,
\begin{equation}\label{nc:eq:residualplusfree}
    \mathcal E_\e[S^\pm]
    =\mp \e\tr\bigl(B_{\mathcal O}((A_\pm)_{\mathcal O\mathcal O})^{-1}B_{\mathcal O}^T\bigr),
\end{equation}
almost everywhere, and hence \eqref{nc:eq:plusestimate}--\eqref{nc:eq:minusestimate} hold almost everywhere, including points whose optimizing momenta lie on $\partial P_R$.

\smallskip\noindent
\emph{Passage to viscosity inequalities.}

To obtain the viscosity inequalities, mollify $S\in C^{1,1}_{\mathrm{loc}}$ locally in space and time, obtaining $S_h\to S$ in $C^1_{\mathrm{loc}}$. If $\mathcal E_\e[S]\le a(s)$ almost everywhere, with $a$ continuous, convolution and continuity of $F$, $V$, and $a$ give
\[
    \mathcal E_\e[S_h]\le a(s)+o(1),
\]
where the error tends locally uniformly to zero as $h\to0$ for fixed $\e>0$. Viscosity stability therefore gives $\mathcal E_\e[S]\le a(s)$ in the viscosity sense. The same argument applies to lower inequalities. Thus \eqref{nc:eq:plusestimate}--\eqref{nc:eq:minusestimate} hold in the viscosity sense.
\end{proof}

\section{The subquadratic regime}\label{sec:subquadratic}
Throughout this section, we assume $1<m<2$, $V\in W^{1,\infty}(\T^n)$, and $g:\R^n\to\R$ is globally $K$-Lipschitz. We allow both constant and nonconstant potentials. In this subquadratic kinetic energy setting, the Hessian of the Hamiltonian is no longer degenerate at $p = 0$. Instead, it is singular. A natural remedy is to consider a regularization that can be controlled. In particular, we can approximate the Hamiltonian arbitrarily well by a smooth uniformly convex perturbation. This approximation has a non-degenerate Hessian and hence can allow for constant potentials. This is the reason for why the rates of convergence are the same for constant and nonconstant potentials. 

To prove the convergence estimate in Theorem~\ref{thm:subquadratic}, as mentioned above we first regularize the kinetic energy and obtain estimates independent of the regularization parameter. The upper bound uses the same forward-envelope construction as Section~\ref{nc:subsec:rate}. We obtain these bounds from the linearized cell equation and a one-sided estimate for the momentum Hessian of the corrector. For the lower bound, we discretize the momentum cube and use an approximation of the minimum of the corresponding exact solutions. Finally, comparison allows us to remove the regularization.

\subsection{Regularization and uniform cell estimates}\label{sq:subsec:regularization}

For $0<\eta\le1$, set
\begin{equation*}\label{sq:eq:regularization}
    F_\eta(p)=\frac{(|p|^2+\eta^2)^{m/2}}{m},
    \qquad \delta_\eta=\frac{\eta^m}{m}.
\end{equation*}
Since $0<\frac m2<1$,we have that the map $x\mapsto (x)^{m/2}$ is concave and thus subadditive. It then follows that
\begin{equation}\label{sq:eq:kinetic-comparison}
    F\le F_\eta\le F+\delta_\eta
    \qquad\text{on }\R^n.
\end{equation}
Let $\chi_\eta$ and $\Hbar_\eta$ solve the regularized cell problem
\begin{equation}\label{sq:eq:cell}
    -\Delta_y\chi_\eta+F_\eta(p+D_y\chi_\eta)+V(y)=\Hbar_\eta(p),
    \qquad \int_{\T^n}\chi_\eta(y,p)\dd y=0.
\end{equation}
We denote by $u_\eta^\e$ and $u_\eta$ the solutions of
\begin{equation}\label{sq:eq:CP}
\begin{cases}
    (u_\eta^\e)_t+F_\eta(Du_\eta^\e)+V(x/\e)=\e\Delta u_\eta^\e
        &\text{in }\R^n\times(0,\infty),\\
    u_\eta^\e(x,0)=g(x)&\text{on }\R^n,
\end{cases}
\end{equation}
and
\begin{equation}\label{sq:eq:effective}
\begin{cases}
    (u_\eta)_t+\Hbar_\eta(Du_\eta)=0
        &\text{in }\R^n\times(0,\infty),\\
    u_\eta(x,0)=g(x)&\text{on }\R^n.
\end{cases}
\end{equation}
We use the usual cell-problem and comparison theory; see \cite{Evans,AT,CIL1992}. For each fixed $\eta>0$, Proposition~\ref{app:prop:corrector-regularity} applies to $(\chi_\eta,\Hbar_\eta)$ and justifies twice differentiating the cell equation in momentum as an identity in $L^r(\T^n)$ for $r>n$. The estimates below are uniform in $\eta$ and do not require an upper bound for $D^2F_\eta$ independent of $\eta$.

Let us denote the residual for \eqref{sq:eq:CP} by
\begin{equation}\label{sq:eq:residual}
    \mathcal E_{\e,\eta}[W]
    =W_s+F_\eta(D_zW)+V(z/\e)-\e\Delta_zW.
\end{equation}
Fix $R=K+1$ and write $P_R=[-R,R]^n$, as in Section~\ref{nc:subsec:rate}. We first record the uniform estimates used in both bounds. The cell estimates themselves hold on every bounded momentum cube.

We first collect the uniform estimates for the regularized cell problem that will be used throughout this section. In particular, the following lemma shows that the relevant cell gradients remain in a bounded region where $F_\eta$ is uniformly convex, with a convexity constant independent of $\eta$.

\begin{lem}\label{sq:lem:cell-bounds}
There are constants $Q,M_0,M_1,M_H$, depending only on $n,m,V,R$, such that, for every $0<\eta\le1$,
\begin{equation}\label{sq:eq:cell-bounds}
\begin{aligned}
    |p+D_y\chi_\eta(y,p)|&\le Q,
    &|\chi_\eta(y,p)|&\le M_0,
        &&(y,p)\in\T^n\times P_R,\\
    |D\Hbar_\eta(p)|&\le M_1,
    &|\Hbar_\eta(p)|&\le M_H,
        &&p\in P_R.
\end{aligned}
\end{equation}
Moreover,
\begin{equation}\label{sq:eq:kinetic-convexity}
    D^2F_\eta(q)\ge\lambda I\quad\text{for }|q|\le Q,
    \qquad \lambda=(m-1)(1+Q^2)^{(m-2)/2}>0.
\end{equation}
For every finite $\ell>1$, there is also $C_\ell=C(n,m,V,R,\ell)$ such that
\begin{equation}\label{sq:eq:spatial-regularity}
    \sup_{p\in P_R}\|\chi_\eta(\cdot,p)\|_{W^{3,\ell}(\T^n)}
    \le C_\ell.
\end{equation}
\end{lem}

\begin{proof}
Evaluating \eqref{sq:eq:cell} at a maximum and a minimum of $\chi_\eta(\cdot,p)$ gives
\begin{equation}\label{sq:eq:cell-constant-bounds}
    F_\eta(p)+\min_{\T^n}V
    \le\Hbar_\eta(p)
    \le F_\eta(p)+\max_{\T^n}V.
\end{equation}
Together with \eqref{sq:eq:kinetic-comparison}, this proves the bound for $\Hbar_\eta$ on $P_R$.

For the gradient bound, first suppose that $V$ is smooth. Fix $p\in P_R$, put $\chi=\chi_\eta(\cdot,p)$, and set $w=|D_y\chi|^2/2$. Differentiating \eqref{sq:eq:cell} in $y$ and multiplying by $D_y\chi$ gives
\[
    -\Delta_y w+DF_\eta(p+D_y\chi)\cdot D_yw
    +|D_y^2\chi|^2=-D_yV\cdot D_y\chi.
\]
At a maximum point $y_*$ of $w$, write $A=|D_y\chi(y_*)|$. Then
\[
    |D_y^2\chi(y_*)|^2\le\|DV\|_\infty A,
    \qquad |\Delta_y\chi(y_*)|
    \le\sqrt{n\|DV\|_\infty A}.
\]
We will show that $A$ must be bounded by some constant independent of $\eta$. Along with the fact that $p\in P_R$, this will imply the uniform estimate on $|p + D_y\chi|$ in \eqref{sq:eq:cell-bounds}.
Using the cell equation and \eqref{sq:eq:cell-constant-bounds}, we obtain
\begin{align} \label{sq:eq:upper bound kinetic}
    F_\eta(p+D_y\chi(y_*)) &= \Hbar(p)  - V(y^*) + \Del_y\chi(y^*) \notag\\
    & \le  F_\eta(p) + [\max_{\T^n} V - V(y^*)]  + \sqrt{n\|DV\|_\infty A}\notag\\
    & \le \frac{(nR^2 + 1)^{m/2}}{m} + \osc_{\T^n}V + \sqrt{n\|DV\|_\infty A}\notag\\
    &\le C+\sqrt{n\|DV\|_\infty A}.
\end{align}
On the other hand, by \eqref{sq:eq:kinetic-comparison} and the reverse triangle inequality we have that 
\begin{align*} 
    F_\eta(p+ D_y\chi(y^*)) \ge \frac{|p+D_y\chi(y^*)|^{m}}{m} \ge \frac{|A - |p||^{m}}{m}.
\end{align*}
Clearly,  $|A - |p|| \ge A - |p| \ge A - \sqrt nR$. Without loss of generality, we can assume that $A \ge 2\sqrt nR$. Otherwise, we have bounded $A$ and we are done. It follows that 
\begin{align} \label{sq:eq:lower bound kinetic}
    F_\eta(p+ D_y\chi(y^*)) \ge \frac{(A - \sqrt nR)^{m}}{m} \ge \frac{A^m}{2^mm}.
\end{align}
Since $m>1$, \eqref{sq:eq:upper bound kinetic}--\eqref{sq:eq:lower bound kinetic} bound $A$ independently of $\eta$ and $p\in P_R$. Thus $|p+D_y\chi_\eta|\le Q$. The normalization in \eqref{sq:eq:cell} then gives $|\chi_\eta|\le M_0$. For Lipschitz $V$, smooth periodic approximation preserves the bounds for $V$ and $DV$. Moreover the estimates pass to the normalized correctors by elliptic compactness.

For a unit vector $e$, let $a=\partial_e\chi_\eta(\cdot,p)$ and $q=p+D_y\chi_\eta$. Differentiating \eqref{sq:eq:cell} in momentum yields
\begin{equation}\label{sq:eq:first-cell}
    -\Delta_y a+DF_\eta(q)\cdot D_ya
    =\partial_e\Hbar_\eta(p)-DF_\eta(q)\cdot e.
\end{equation}
At a maximum and a minimum of $a$, this identity bounds $\partial_e\Hbar_\eta(p)$ between the minimum and maximum of $DF_\eta(q)\cdot e$. Since
\[
    |DF_\eta(q)|=(|q|^2+\eta^2)^{(m-2)/2}|q|
    \le |q|^{m-1},
\]
we may take $M_1=Q^{m-1}$.

Next, direct differentiation gives
\[
    D^2F_\eta(q)
    =(|q|^2+\eta^2)^{(m-2)/2}I
    +(m-2)(|q|^2+\eta^2)^{(m-4)/2}q\otimes q.
\]
Consequently,
\[
    D^2F_\eta(q)
    \ge(m-1)(|q|^2+\eta^2)^{(m-2)/2}I
    \ge\lambda I\qquad (|q|\le Q),
\]
which proves \eqref{sq:eq:kinetic-convexity}.

To prove \eqref{sq:eq:spatial-regularity}, rewrite the cell equation as
\[
    \Delta_y\chi_\eta
    =F_\eta(p+D_y\chi_\eta)+V-\Hbar_\eta(p).
\]
The right-hand side is uniformly bounded, so the periodic Poisson estimate gives a uniform $W^{2,\ell}$ bound. Moreover,
\[
    D_y\bigl(F_\eta(p+D_y\chi_\eta)\bigr)
    =D_y^2\chi_\eta\,DF_\eta(p+D_y\chi_\eta)
\]
is uniformly bounded in $L^\ell$, because $|DF_\eta(q)|\le Q^{m-1}$. Since $DV\in L^\infty$, a further Poisson estimate proves \eqref{sq:eq:spatial-regularity}. This step uses only the first derivative of $F_\eta$, whose bound is uniform in $\eta$.
\end{proof}

The next lemma strengthens these estimates to the momentum derivatives needed for the upper envelope. We use the same differentiated cell identities as in Section~\ref{nc:subsec:convexity}, but keep track of the dependence on $\eta$.

\begin{lem}\label{sq:lem:momentum-bounds}
There are constants $M_2<\infty$ and $\kappa>0$, depending only on $n,m,V,R$, such that, for every $0<\eta\le1$,
\begin{align}
    |D_p\chi_\eta(y,p)|+\|D_yD_p\chi_\eta(y,p)\|_F
        &\le M_2,
        &&(y,p)\in\T^n\times P_R,\label{sq:eq:momentum-bounds}\\
    D^2\Hbar_\eta(p)&\ge\kappa I,
        &&p\in P_R.\label{sq:eq:effective-convexity}
\end{align}
In particular, $\Hbar_\eta$ is strictly convex on $\R^n$ for each fixed $\eta>0$.
\end{lem}

\begin{proof}
Fix $p\in P_R$ and $0<\eta\le1$, and set
\begin{equation}\label{sq:eq:linearized-cell}
    q=p+D_y\chi_\eta,\qquad b=DF_\eta(q),\qquad
    \mathcal L_{\eta,p}=-\Delta_y+b\cdot D_y.
\end{equation}
We have $\|b\|_\infty\le Q^{m-1}$ by Lemma~\ref{sq:lem:cell-bounds}. Let $\rho_{\eta,p}$ be its normalized invariant density, as in \eqref{nc:eq:density}. Lemma~\ref{app:lem:invariant-density} gives constants independent of $p\in P_R$ and $\eta$ such that
\begin{equation}\label{sq:eq:density-bounds}
    0<c_\rho\le\rho_{\eta,p}\le C_\rho,
    \qquad \int_{\T^n}\rho_{\eta,p}\dd y=1.
\end{equation}
Only the bound for $b$, not for its derivatives, enters these constants.

\smallskip\noindent
\emph{First momentum derivatives.}
For a unit vector $e$, write $a_e=\partial_e\chi_\eta(\cdot,p)$. Integrating \eqref{sq:eq:first-cell} against $\rho_{\eta,p}$ gives
\[
    \partial_e\Hbar_\eta(p)=\int_{\T^n}b\cdot e\,\rho_{\eta,p}\dd y,
    \qquad
    \|\mathcal L_{\eta,p}a_e\|_\infty
    =\|\partial_e\Hbar_\eta(p)-b\cdot e\|_\infty
    \le2Q^{m-1}.
\]
Differentiating the normalization in \eqref{sq:eq:cell} gives $\int_{\T^n}a_e\dd y=0$. Applying Corollary~\ref{app:cor:drift-inverse} therefore yields $\|a_e\|_\infty\le C$, uniformly in $\eta,p,e$.

To bound $D_ya_e$, use $\Delta_ya_e=b\cdot D_ya_e-\mathcal L_{\eta,p}a_e$. For $\ell>\max\{n,2\}$, the periodic Poisson estimate gives
\[
    \|a_e\|_{W^{2,\ell}}
    \le C\bigl(\|b\|_\infty\|D_ya_e\|_{L^\ell}
        +\|\mathcal L_{\eta,p}a_e\|_{L^\ell}
        +\|a_e\|_{L^\ell}\bigr).
\]
Interpolation bounds $\|D_ya_e\|_{L^\ell}$ by
$\delta\|a_e\|_{W^{2,\ell}}+C_\delta\|a_e\|_{L^\ell}$. Choosing $\delta$ small enough absorbs the first term. The embedding $W^{2,\ell}\hookrightarrow C^{1,\beta}$, $\beta=1-n/\ell>0$, now gives \eqref{sq:eq:momentum-bounds}.

\smallskip\noindent
\emph{Uniform lower curvature.}
Set $w_e=\partial_{ee}\chi_\eta$ and $r_e=e+D_ya_e$. As in \eqref{nc:eq:secondcell}--\eqref{nc:eq:Hessianidentity}, twice differentiating the cell equation gives
\begin{align}
    \mathcal L_{\eta,p}w_e+r_e^TD^2F_\eta(q)r_e
        &=e^TD^2\Hbar_\eta(p)e,\label{sq:eq:second-cell}\\
    e^TD^2\Hbar_\eta(p)e
        &=\int_{\T^n}r_e^TD^2F_\eta(q)r_e\,
            \rho_{\eta,p}\dd y.\label{sq:eq:hessian-identity}
\end{align}
Using \eqref{sq:eq:kinetic-convexity} and \eqref{sq:eq:density-bounds}, we obtain
\begin{align*}
    e^TD^2\Hbar_\eta(p)e
    &\ge\lambda c_\rho\int_{\T^n}|e+D_ya_e|^2\dd y\\
    &=\lambda c_\rho\left(|e|^2+
        \int_{\T^n}|D_ya_e|^2\dd y\right)
    \ge\lambda c_\rho|e|^2.
\end{align*}
The middle equality follows from periodicity, which gives $\int_{\T^n}D_ya_e\dd y=0$. Taking $\kappa=\lambda c_\rho$ proves \eqref{sq:eq:effective-convexity}. The same argument applies on every bounded momentum cube, so $\Hbar_\eta$ is strictly convex everywhere.
\end{proof}

\begin{rem}
In the superquadratic case, Proposition~\ref{nc:prop:convexity} uses nonconstancy of $V$ to rule out the degenerate effective curvature. Here \eqref{sq:eq:kinetic-convexity} already supplies a uniform positive lower bound for $D^2F_\eta$ evaluated at the cell gradients. Together with \eqref{sq:eq:density-bounds}, it gives a lower bound for $D^2\Hbar_\eta$ independent of $\eta$, including when $V$ is constant.
\end{rem}

\subsection{Upper bound}\label{sq:subsec:upper}

The forward envelope and its comparison with the Hopf--Lax formula are the same as in the upper-bound proof of Theorem~\ref{thm:nonconst_V_super}. We cannot, however, use the constants in \eqref{nc:eq:constants} directly. An absolute bound for $\|D^2_{pp}\chi_\eta\|$ may depend on $\eta$. The following one-sided relative estimate is sufficient to make the forward profile strongly concave with a time shift independent of $\eta$.

\begin{lem}\label{sq:lem:relative-curvature}
There is $C_0=C(n,m,V,R)$, independent of $\eta$, such that
\begin{equation}\label{sq:eq:relative-curvature}
    D^2_{pp}\chi_\eta(y,p)\le C_0D^2\Hbar_\eta(p)
    \qquad\text{on }\T^n\times P_R.
\end{equation}
The inequality is understood in the sense of quadratic forms.
\end{lem}

\begin{proof}
Use the notation of \eqref{sq:eq:linearized-cell}--\eqref{sq:eq:second-cell} and put
\[
    \alpha=e^TD^2\Hbar_\eta(p)e,
    \qquad f=r_e^TD^2F_\eta(q)r_e\ge0.
\]
Then \eqref{sq:eq:hessian-identity} gives $\alpha=\int_{\T^n}f\rho_{\eta,p}\dd y\ge0$, and \eqref{sq:eq:second-cell} becomes
\[
    \mathcal L_{\eta,p}w_e=\alpha-f\le\alpha,
    \qquad \int_{\T^n}w_e\dd y=0.
\]
Proposition~\ref{app:prop:one-sided-drift} yields
\[
    \partial_{ee}\chi_\eta(y,p)\le C_0\alpha
        =C_0e^TD^2\Hbar_\eta(p)e.
\]
Its constant depends only on $n$ and $\|b\|_\infty\le Q^{m-1}$. Since this holds for every direction $e$, it proves \eqref{sq:eq:relative-curvature}. In particular, the argument does not use a uniform upper bound for $f$ or for $D^2F_\eta$.
\end{proof}

Now we are ready to construct our supersolution to the microscopic equation. Fix $\eta$ and write $h=\Hbar_\eta$ and $\chi=\chi_\eta$. Choose
\begin{equation}\label{sq:eq:upper-constants}
    d=C_0+1,\qquad M_B=\sqrt n+M_2,\qquad
    C_1=\frac{M_B^2}{\kappa},\qquad C_2=dM_H+M_0.
\end{equation}
All these constants are independent of $\eta$. For a base point $z_0\in\R^n$, define
\begin{equation}\label{sq:eq:upper-envelope}
\begin{aligned}
    J^+_{\eta,z_0}(z,s,p)
        &=p\cdot(z-z_0)-(s+d\e)h(p)+\e\chi(z/\e,p),\\
    S^+_{\eta,z_0}(z,s)
        &=\max_{p\in P_R}J^+_{\eta,z_0}(z,s,p),\qquad s\ge0.
\end{aligned}
\end{equation}

\begin{prop}\label{sq:prop:upper-envelope}
For each fixed $\eta,\e>0$, the maximizing momentum in \eqref{sq:eq:upper-envelope} is unique and locally Lipschitz, and $S^+_{\eta,z_0}\in C^{1,1}_{\mathrm{loc}}$. Moreover,
\begin{equation}\label{sq:eq:upper-residual}
    -\frac{C_1\e}{s+\e}
    \le\mathcal E_{\e,\eta}[S^+_{\eta,z_0}]\le0
    \qquad\text{in }\R^n\times(0,\infty)
\end{equation}
in the viscosity sense, with $C_1$ independent of $\eta$.
\end{prop}

\begin{proof}
Set
\[
    A=-D^2_{pp}J^+_{\eta,z_0}
      =(s+d\e)D^2h-\e D^2_{pp}\chi,
    \qquad B=I+D_yD_p\chi.
\]
The new curvature input is \eqref{sq:eq:relative-curvature}. It gives
\begin{equation}\label{sq:eq:upper-A}
    A\ge\bigl(s+(d-C_0)\e\bigr)D^2h
      =(s+\e)D^2h\ge\kappa(s+\e)I,
    \qquad \|B\|_F\le M_B.
\end{equation}
This replaces \eqref{nc:eq:Aplus}; the rest of the envelope calculation is unchanged. In particular, the proofs of Lemmas~\ref{nc:lem:optimizers} and~\ref{nc:lem:envelope-regularity} apply with \eqref{sq:eq:upper-A} and give the stated uniqueness and regularity. For fixed $\eta$, the cell regularity required there is given by Proposition~\ref{app:prop:corrector-regularity}.

For completeness, the residual identity is \eqref{nc:eq:residualplusfree} with the forward sign. At almost every point, let $\mathcal O$ be the free coordinates of the maximizing momentum. Then
\begin{equation*}\label{sq:eq:upper-trace}
    \mathcal E_{\e,\eta}[S^+_{\eta,z_0}]
    =-\e\tr\bigl(B_{\mathcal O}
        (A_{\mathcal O\mathcal O})^{-1}B_{\mathcal O}^T\bigr).
\end{equation*}
For an interior maximizer, this is $-\e\tr(BA^{-1}B^T)$. If $\mathcal O$ is empty, the correction is zero. The treatment of boundary coordinates is exactly the one in \eqref{nc:eq:freeplus}.

Every principal submatrix satisfies $A_{\mathcal O\mathcal O}\ge\kappa(s+\e)I$, so
\[
    0\le\tr\bigl(B_{\mathcal O}
        (A_{\mathcal O\mathcal O})^{-1}B_{\mathcal O}^T\bigr)
    \le\frac{\|B_{\mathcal O}\|_F^2}{\kappa(s+\e)}
    \le\frac{C_1}{s+\e}.
\]
Thus \eqref{sq:eq:upper-residual} holds almost everywhere. The local mollification and viscosity-stability argument at the end of Section~\ref{nc:subsec:estimates} gives the viscosity inequalities for each fixed $\eta,\e$.
\end{proof}

\begin{prop}\label{sq:prop:regularized-upper}
For every $0<\eta\le1$, $0<\e<1$, $x\in\R^n$, and $t>0$,
\begin{equation}\label{sq:eq:regularized-upper}
    u_\eta^\e(x,t)-u_\eta(x,t)
    \le C\e\left[1+\log\left(1+\frac{t}{\e}\right)\right],
\end{equation}
where $C=C(n,m,V,K)$ is independent of $\eta$.
\end{prop}

\begin{proof}
We follow the comparison argument in \eqref{nc:eq:upperbarrier}--\eqref{nc:eq:upperrate}, with the constants in \eqref{sq:eq:upper-constants}. For each $z_0\in\R^n$, set
\begin{equation}\label{sq:eq:upper-barrier}
    U_{z_0}(z,s)=g(z_0)+S^+_{\eta,z_0}(z,s)+C_2\e
        +C_1\e\log\left(1+\frac{s}{\e}\right).
\end{equation}
The logarithmic term has derivative $C_1\e/(s+\e)$, so \eqref{sq:eq:upper-residual} gives $\mathcal E_{\e,\eta}[U_{z_0}]\ge0$.

The initial-data comparison is the same as in the superquadratic proof: testing the maximum with $p=K(z-z_0)/|z-z_0|$ when $z\ne z_0$, and with $p=0$ otherwise, gives
\[
    S^+_{\eta,z_0}(z,0)\ge K|z-z_0|-C_2\e,
    \qquad U_{z_0}(z,0)\ge g(z_0)+K|z-z_0|\ge g(z).
\]
Hence comparison yields $u_\eta^\e\le U_{z_0}$.

Likewise, the dual estimate \eqref{nc:eq:plusdualbound} becomes
\[
    S^+_{\eta,z_0}(x,t)
    \le t\Lbar_\eta\left(\frac{x-z_0}{t}\right)+C_2\e,
    \qquad
    \Lbar_\eta(v)=\sup_{p\in\R^n}\{p\cdot v-\Hbar_\eta(p)\}.
\]
Taking the infimum over $z_0$ in \eqref{sq:eq:upper-barrier} and using the Hopf--Lax formula for \eqref{sq:eq:effective}, we obtain
\[
    u_\eta^\e(x,t)-u_\eta(x,t)
    \le2C_2\e+C_1\e\log\left(1+\frac{t}{\e}\right).
\]
This proves \eqref{sq:eq:regularized-upper}. All constants are uniform in $\eta$ by Lemmas~\ref{sq:lem:cell-bounds}--\ref{sq:lem:relative-curvature}.
\end{proof}

\subsection{Lower bound}\label{sq:subsec:lower}

Fix $0<\eta\le1$ and, for readability, write
\[
    h=\Hbar_\eta,\qquad \chi=\chi_\eta.
\]
We use the residual \eqref{sq:eq:residual} with the goal to construct an appropriate subsolution $W$ satisfying $\mathcal E_{\e,\eta}[W]\le0$ and $W(z,0)\le g(z)$ for every $z\in\R^n$. The one-sided curvature estimate \eqref{sq:eq:relative-curvature} controls the forward maximum, but does not give the opposite Hessian bound needed for the backward minimum in \eqref{nc:eq:Sminus}. We therefore discretize the compact set of admissible momenta $P_R = [-R,R]^n$ and consider a soft minimum below, whose residual is controlled directly by the uniform convexity of the regularized power kinetic energy \eqref{sq:eq:kinetic-convexity}.

To that end, fix a target $(x,t)\in\R^n\times(0,\infty)$. We choose the grid spacing so that its contribution to the initial-data comparison is of order $\e$. See the following lemma for the technical statements along with some useful properties of the momentum grid. 

\begin{lem}\label{sq:lem:grid}
Set
\begin{equation*}\label{sq:eq:grid-spacing}
    \delta_p=\frac{\e}{t+\e}=\frac{1}{1+t/\e}.
\end{equation*}
There is a grid $\{p_1,\ldots,p_N\}\subset P_R$ containing every corner of $P_R$ such that each $p\in P_R$ has a grid point $p_i$ with $|p-p_i|\le\sqrt n\,\delta_p$. Moreover,
\begin{equation}\label{sq:eq:grid-count}
    N\le C_R(1+t/\e)^n,
    \qquad \log N\le\log C_R+n\log(1+t/\e),
    \qquad C_R=(2R+2)^n.
\end{equation}
\end{lem}

\begin{proof}
Divide each interval $[-R,R]$ into $J=\lceil2R/\delta_p\rceil$ equal subintervals and take the Cartesian product of the endpoints. The coordinate spacing is at most $\delta_p$, all corners are included, and
\[
    J\le2R(1+t/\e)+1,\qquad
    N=(J+1)^n\le(2R+2)^n(1+t/\e)^n.
\]
Taking the logarithm gives \eqref{sq:eq:grid-count}.
\end{proof}

For each grid point, let us define
\begin{equation*}\label{sq:eq:profiles}
    J_i(z,s)=p_i\cdot(z-x)+(t-s)h(p_i)
        +\e\chi(z/\e,p_i),\qquad 0\le s\le t.
\end{equation*}
The momentum $p_i$ is fixed. Hence
\[
    (J_i)_s=-h(p_i),\qquad
    D_zJ_i=p_i+D_y\chi(z/\e,p_i),\qquad
    \e\Delta_zJ_i=\Delta_y\chi(z/\e,p_i).
\]
The cell equation~\eqref{sq:eq:cell} therefore gives
\begin{equation}\label{sq:eq:profile-residual}
    \mathcal E_{\e,\eta}[J_i]=0,
    \qquad J_i(x,t)=\e\chi(x/\e,p_i).
\end{equation}
In other words, for each $i = \{1,2,\dots,N\}$ we have that $J_i$ is an exact solution to the regularized microscopic equation. 

To obtain the lower bound, we use the soft minimum
\begin{equation}\label{sq:eq:soft-minimum}
    S^-_{\mathrm{soft}}(z,s)=-\theta\e\log\left(
        \sum_{i=1}^N e^{-J_i(z,s)/(\theta\e)}\right),
    \qquad \theta>0.
\end{equation}
The negative sign gives larger weights to smaller values of $J_i$. The next proposition gives both its approximation error and its residual. 

\begin{prop}\label{sq:prop:soft-minimum}
Let $m_*(z,s)=\min_iJ_i(z,s)$. Then
\begin{equation}\label{sq:eq:soft-minimum-bounds}
    m_*-\theta\e\log N\le S^-_{\mathrm{soft}}\le m_*.
\end{equation}
If $\theta\ge2/\lambda$, with $\lambda$ as in \eqref{sq:eq:kinetic-convexity}, then
\begin{equation}\label{sq:eq:soft-minimum-residual}
    \mathcal E_{\e,\eta}[S^-_{\mathrm{soft}}]\le0
        \qquad\text{in }\R^n\times(0,t).
\end{equation}
In particular, $\theta$ can be chosen independently of $\eta,\e,x,t$.
\end{prop}

\begin{proof}
Factoring out $e^{-m_*/(\theta\e)}$ in \eqref{sq:eq:soft-minimum}, we obtain
\[
    S^-_{\mathrm{soft}}=m_*-\theta\e\log\left(
        \sum_{i=1}^N e^{-(J_i-m_*)/(\theta\e)}\right).
\]
The sum is between $1$ and $N$, which proves \eqref{sq:eq:soft-minimum-bounds}.

For the residual calculation, denote
\begin{equation*}\label{sq:eq:weights}
    Z=\sum_{j=1}^N e^{-J_j/(\theta\e)},\qquad
    w_i=\frac{e^{-J_i/(\theta\e)}}{Z},\qquad
    q_i=D_zJ_i,\qquad \overline q=\sum_iw_iq_i.
\end{equation*}
We have $w_i\ge0$ and $\sum_iw_i=1$. Differentiating in time and space gives
\begin{equation}\label{sq:eq:soft-first}
    (S^-_{\mathrm{soft}})_s=\sum_iw_i(J_i)_s,\qquad
    D_zS^-_{\mathrm{soft}}=\sum_iw_iD_zJ_i=\overline q.
\end{equation}
Next, differentiate the weights:
\[
    D_zw_i=-\frac{w_i}{\theta\e}q_i
        +\frac{w_i}{\theta\e}\sum_jw_jq_j
        =-\frac{w_i}{\theta\e}(q_i-\overline q).
\]
Taking the divergence in \eqref{sq:eq:soft-first}, we obtain
\begin{align}
    \Delta_zS^-_{\mathrm{soft}}
    &=\sum_iw_i\Delta_zJ_i+\sum_iD_zw_i\cdot q_i\notag\\
    &=\sum_iw_i\Delta_zJ_i
        -\frac{1}{\theta\e}\sum_iw_i|q_i-\overline q|^2.
        \label{sq:eq:soft-laplacian}
\end{align}
Here we used $\sum_iw_i(q_i-\overline q)=0$. Write
\[
    \mathcal V=\sum_iw_i|q_i-\overline q|^2.
\]
Substituting \eqref{sq:eq:soft-first}--\eqref{sq:eq:soft-laplacian} into the residual and using \eqref{sq:eq:profile-residual} gives
\begin{align}
    \mathcal E_{\e,\eta}[S^-_{\mathrm{soft}}]
    &=\sum_iw_i\bigl((J_i)_s-\e\Delta_zJ_i+V(z/\e)\bigr)
        +F_\eta(\overline q)+\frac{\mathcal V}{\theta}\notag\\
    &=F_\eta(\overline q)-\sum_iw_iF_\eta(q_i)
        +\frac{\mathcal V}{\theta}.
        \label{sq:eq:soft-residual-identity}
\end{align}

By \eqref{sq:eq:cell-bounds}, $|q_i|\le Q$, and $|\overline q|\le Q$ because it is a weighted average. Thus every segment connecting $\overline q$ to $q_i$ lies in the ball where \eqref{sq:eq:kinetic-convexity} holds. Taylor's formula gives
\[
    F_\eta(q_i)\ge F_\eta(\overline q)
        +DF_\eta(\overline q)\cdot(q_i-\overline q)
        +\frac{\lambda}{2}|q_i-\overline q|^2.
\]
Multiplying by $w_i$ and summing cancels the linear term. Consequently,
\[
    F_\eta(\overline q)-\sum_iw_iF_\eta(q_i)
    \le-\frac{\lambda}{2}\mathcal V.
\]
Together with \eqref{sq:eq:soft-residual-identity}, this yields
\[
    \mathcal E_{\e,\eta}[S^-_{\mathrm{soft}}]
    \le\left(\frac1\theta-\frac\lambda2\right)\mathcal V\le0
\]
whenever $\theta\ge2/\lambda$.
\end{proof}

We now fix $\theta=2/\lambda$. To use the comparison principle, we need to show that
\[
    u_\eta(x,t)+S^-_{\mathrm{soft}}(z,0)-C\e\le g(z)
        \qquad\text{for every }z\in\R^n.
\]
There is no guaranteed smallness of $|z-x|$, so we consider near and far regions. The effective solution has the Hopf--Lax representation with
\begin{equation}\label{sq:eq:duals}
    \Lbar_\eta(v)=\sup_{p\in\R^n}\{p\cdot v-h(p)\},
    \qquad L_{R,\eta}(v)=\max_{p\in P_R}\{p\cdot v-h(p)\}.\end{equation}
Lemma~\ref{app:lem:general-truncation} applies with $h=\Hbar_\eta$, which is strictly convex by Lemma~\ref{sq:lem:momentum-bounds} and superlinear by~\eqref{sq:eq:cell-constant-bounds}. Thus
\begin{equation}\label{sq:eq:truncatedHL}
    u_\eta(x,t)=\min_{z\in\R^n}
        \left\{g(z)+tL_{R,\eta}\left(\frac{x-z}{t}\right)\right\}.
\end{equation}
In particular, for every $z\in\R^n$,
\begin{equation}\label{sq:eq:minimum-inequality}
    u_\eta(x,t)+\min_{p\in P_R}
        \{p\cdot(z-x)+th(p)\}\le g(z).
\end{equation}

\begin{lem}\label{sq:lem:initial-comparison}
There is $C=C(n,m,V,K)$, independent of $\eta,\e,x,t$, such that
\begin{equation}\label{sq:eq:initial-comparison}
    u_\eta(x,t)+S^-_{\mathrm{soft}}(z,0)\le g(z)+C\e
        \qquad\text{for every }z\in\R^n.
\end{equation}
\end{lem}

\begin{proof}
\emph{The far region.}
Suppose $|z-x|\ge t\osc_{P_R}h$. Choose a corner $p_c\in P_R$ with signs opposite to those of $z-x$. Then
\[
    p_c\cdot(z-x)=-R\sum_{j=1}^n|z_j-x_j|
    \le-R|z-x|.
\]
Taking $z=x$ in \eqref{sq:eq:truncatedHL} gives
\[
    u_\eta(x,t)\le g(x)+tL_{R,\eta}(0)
        =g(x)-t\min_{p\in P_R}h(p).
\]
Therefore,
\begin{align*}
    u_\eta(x,t)+p_c\cdot(z-x)+th(p_c)
    &\le g(x)-R|z-x|+t\osc_{P_R}h\\
    &\le g(z)+(K-R)|z-x|+t\osc_{P_R}h\\
    &=g(z)-|z-x|+t\osc_{P_R}h\\
    &\le g(z).
\end{align*}
We used $R=K+1$. The grid contains $p_c$, and \eqref{sq:eq:cell-bounds} gives $\e\chi(z/\e,p_c)\le M_0\e$. Hence
\begin{equation*}\label{sq:eq:far-comparison}
    u_\eta(x,t)+\min_iJ_i(z,0)\le g(z)+M_0\e.
\end{equation*}
Since $S^-_{\mathrm{soft}}\le\min_iJ_i$, this proves \eqref{sq:eq:initial-comparison} in the far region.

\smallskip\noindent
\emph{The near region.}
Suppose now that $|z-x|\le t\osc_{P_R}h$. Consider
\[
    \Psi_z(p)=p\cdot(z-x)+th(p).
\]
Its Lipschitz constant on $P_R$ is at most $t(\osc_{P_R}h+M_1)$. Indeed,
\[
    |D_p\Psi_z(p)|=|(z-x)+tDh(p)|
    \le t\osc_{P_R}h+tM_1\le Ct,
\]
where $C$ is independent of $\eta$ by \eqref{sq:eq:cell-bounds}. Let $p^*$ minimize $\Psi_z$ on $P_R$. By Lemma~\ref{sq:lem:grid}, there is a grid point $p_i$ with $|p_i-p^*|\le\sqrt n\,\delta_p$, so
\begin{equation}\label{sq:eq:near-grid}
    |\Psi_z(p_i)-\Psi_z(p^*)|
    \le Ct\sqrt n\,\delta_p
    \le C\e.
\end{equation}
Applying \eqref{sq:eq:minimum-inequality} and then \eqref{sq:eq:near-grid} gives
\[
    u_\eta(x,t)+\Psi_z(p_i)
    \le g(z)+\Psi_z(p_i)-\Psi_z(p^*)
    \le g(z)+C\e.
\]
Adding the corrector term and using \eqref{sq:eq:cell-bounds}, we conclude
\begin{equation*}\label{sq:eq:near-comparison}
    u_\eta(x,t)+\min_jJ_j(z,0)
    \le u_\eta(x,t)+J_i(z,0)
    \le g(z)+C\e.
\end{equation*}
Again $S^-_{\mathrm{soft}}\le\min_jJ_j$, which proves \eqref{sq:eq:initial-comparison} in the near region.
\end{proof}

We now combine the subsolution estimate in Proposition~\ref{sq:prop:soft-minimum} with the initial-data comparison in Lemma~\ref{sq:lem:initial-comparison}.

\begin{prop}\label{sq:prop:regularized-lower}
For every $0<\eta\le1$, $0<\e<1$, $x\in\R^n$, and $t>0$,
\begin{equation}\label{sq:eq:regularized-lower}
    u_\eta^\e(x,t)-u_\eta(x,t)
    \ge-C\e\left[1+\log\left(1+\frac{t}{\e}\right)\right],
\end{equation}
where $C=C(n,m,V,K)$ is independent of $\eta$.
\end{prop}

\begin{proof}
Fix $(x,t)$ and construct $S^-_{\mathrm{soft}}$ as above. With $C$ from Lemma~\ref{sq:lem:initial-comparison}, define
\[
    W(z,s)=u_\eta(x,t)+S^-_{\mathrm{soft}}(z,s)-C\e,
        \qquad 0\le s\le t.
\]
Then \eqref{sq:eq:soft-minimum-residual} and \eqref{sq:eq:initial-comparison} give
\[
    \mathcal E_{\e,\eta}[W]\le0,
    \qquad W(z,0)\le g(z).
\]
The comparison principle for \eqref{sq:eq:CP} yields $W\le u_\eta^\e$; see \cite{AT,CIL1992}. At the target point,
\begin{align*}
    u_\eta(x,t)-u_\eta^\e(x,t)
    &\le C\e-S^-_{\mathrm{soft}}(x,t)\\
    &\le C\e-\min_iJ_i(x,t)+\theta\e\log N\\
    &\le (C+M_0)\e+\theta\e\log N.
\end{align*}
Here we used \eqref{sq:eq:soft-minimum-bounds}, \eqref{sq:eq:profile-residual}, and the corrector bound in \eqref{sq:eq:cell-bounds}. Substituting \eqref{sq:eq:grid-count} proves \eqref{sq:eq:regularized-lower}.
\end{proof}

\subsection{Removal of the regularization}\label{sq:subsec:removal}

It remains to compare the regularized problems with \eqref{eq:CP} and \eqref{eq:effective}. The kinetic-energy bound \eqref{sq:eq:kinetic-comparison} gives the same bound for the effective Hamiltonians, and comparison then gives an error of at most $t\delta_\eta$ for each solution.

\begin{prop}\label{sq:prop:regularization-comparison}
For $0<\eta\le1$ with $\del_\eta = \frac{\eta^m}{m}$,
\begin{equation}\label{sq:eq:effective-comparison}
    \Hbar\le\Hbar_\eta\le\Hbar+\delta_\eta
        \qquad\text{on }\R^n.
\end{equation}
Moreover, for every $x\in\R^n$ and $t\ge0$,
\begin{align}
    -t\delta_\eta&\le u_\eta^\e(x,t)-u^\e(x,t)\le0,
        \label{sq:eq:oscillatory-comparison}\\
    -t\delta_\eta&\le u_\eta(x,t)-u(x,t)\le0.
        \label{sq:eq:solution-comparison}
\end{align}
\end{prop}

\begin{proof}

We begin by proving \eqref{sq:eq:effective-comparison}. Fix $p$ and recall that the effective Hamiltonian is the infimum of all constants for which there is a periodic subsolution. Explicitly,
\[
    \Hbar(p)=\inf\left\{c\in\R:
    \begin{array}{l}
    \text{there is a periodic viscosity subsolution }w\text{ to}\\
    -\Delta w+F(p+Dw)+V= c
    \end{array}\right\}.
\]
The same characterization holds for $\overline H_\eta$ with $F_\eta$ instead. 

Plugging $\chi_\eta$ into the original non-regularized cell operator and using \eqref{sq:eq:kinetic-comparison} gives
\begin{align*}
    -\Delta\chi_\eta+F(p+D\chi_\eta)+V
    &=\Hbar_\eta(p)
      -\bigl(F_\eta(p+D\chi_\eta)-F(p+D\chi_\eta)\bigr)\le\Hbar_\eta(p).
\end{align*}
Thus, by definition we have $\Hbar(p)\le\Hbar_\eta(p)$. On the other hand, plugging the corrector $\chi(\cdot,p)$ into the residual for the regularized equation along with ~\eqref{sq:eq:kinetic-comparison} gives 
\[
-\Del \chi + F_\eta(p+ D\chi)+ V \le -\Del\chi + F(p+D\chi) +V + \del_\eta = \Hbar(p) + \del_\eta.
\]
Thus $\chi(\cdot,p)$ is a periodic viscosity subsolution of the regularized cell equation with right-hand side $\Hbar(p)+\delta_\eta$. The subsolution characterization gives $\Hbar_\eta(p)\le\Hbar(p)+\delta_\eta$, proving~\eqref{sq:eq:effective-comparison}.

We now focus on the microscopic solutions. By \eqref{sq:eq:kinetic-comparison}, $u^\e$ is a supersolution of \eqref{sq:eq:CP}. Both solutions have initial data $g$, so the comparison principle gives $u_\eta^\e\le u^\e$. For the reverse estimate, set
\[
    v(x,t)=u^\e(x,t)-t\delta_\eta.
\]
Using \eqref{eq:CP}, its residual in the regularized equation is
\[
    v_t+F_\eta(Dv)+V(x/\e)-\e\Delta v
    =-\delta_\eta+F_\eta(Du^\e)-F(Du^\e)\le0.
\]
Thus $v$ is a subsolution with initial data $g$, and comparison gives $u^\e-t\delta_\eta\le u_\eta^\e$. This proves \eqref{sq:eq:oscillatory-comparison}.

Lastly, we look at the macroscopic solutions. By \eqref{sq:eq:effective-comparison}, $u$ is a supersolution of \eqref{sq:eq:effective}, so $u_\eta\le u$. Similarly, $w(x,t)=u(x,t)-t\delta_\eta$ satisfies
\[
    w_t+\Hbar_\eta(Dw)
    =-\delta_\eta+\Hbar_\eta(Du)-\Hbar(Du)\le0
\]
in the viscosity sense. Comparison gives $u-t\delta_\eta\le u_\eta$, proving \eqref{sq:eq:solution-comparison}.
\end{proof}

\begin{proof}[Proof of the convergence estimate in Theorem~\ref{thm:subquadratic}]
Propositions~\ref{sq:prop:regularized-upper} and~\ref{sq:prop:regularized-lower} give
\begin{equation*}\label{sq:eq:regularized-rate}
    |u_\eta^\e(x,t)-u_\eta(x,t)|
    \le C\e\left[1+\log\left(1+\frac{t}{\e}\right)\right],
\end{equation*}
with $C=C(n,m,V,K)$ independent of $\eta$. By Proposition~\ref{sq:prop:regularization-comparison},
\begin{equation*}\label{sq:eq:triangle-comparison}
\begin{aligned}
    |u^\e(x,t)-u(x,t)|
    &\le |u^\e(x,t)-u_\eta^\e(x,t)|
        +|u_\eta^\e(x,t)-u_\eta(x,t)|
        +|u_\eta(x,t)-u(x,t)|\\
    &\le2t\delta_\eta+C\e\left[1+\log\left(1+\frac{t}{\e}\right)\right].
\end{aligned}
\end{equation*}
Sending $\eta\to0^+$ and taking the supremum over $x\in\R^n$ proves \eqref{eq:rate_sub}.
\end{proof}

\section{Establishing optimality of convergence rates}\label{sec:examples}

We construct bounded Lipschitz data attaining the orders in Theorems~\ref{thm:const_V_super}--\ref{thm:subquadratic}. We work on $\mathbb R$, with $\mathbb T=\mathbb R/\mathbb Z$, $F(p)=|p|^m/m$, and $0<\varepsilon<1$. All examples use the truncated cusp $\phi(x)=\min\{|x|,1\}$. The data and potentials are independent of $\varepsilon$. In the last pair of examples, the bound on the data depends on the prescribed time horizon $T$.

For a potential $V$, write $\overline H$ for its effective Hamiltonian and $\overline L=\overline H^*$ for the effective Lagrangian. The normalized one-dimensional cell problem is
\begin{equation}\label{eq:opt-cell}
 -\chi_{yy}(y,p)+F\bigl(p+\chi_y(y,p)\bigr)+V(y)=\overline H(p),
 \qquad \int_{\mathbb T}\chi(y,p)\,dy=0.
\end{equation}
The microscopic equation and the effective Hopf--Lax formula are
\begin{equation}\label{eq:opt-micro}
\begin{cases}
u^\varepsilon_t+F(u^\varepsilon_x)+V(x/\varepsilon)
  = \varepsilon u^\varepsilon_{xx}
  & \text{in }\mathbb R\times(0,\infty),\\
u^\varepsilon(\cdot,0)=g
  & \text{on }\mathbb R.
\end{cases}
\end{equation}

\begin{equation}\label{eq:opt-hl}
u(x,t)=\min_{z\in\mathbb R}
\left\{g(z)+t\overline L\!\left(\frac{x-z}{t}\right)\right\},
\qquad x\in\mathbb R,\quad t>0.
\end{equation}
The minimum exists by the superlinearity of $\overline L$ and the Lipschitz bound on $g$. For a constant potential and $m>2$, the lower bound comes from the cost of steering a diffusion to the cusp. In the logarithmic examples, we subtract an exact cell wave and estimate the remainder by a quadratic Hamilton--Jacobi equation.

For fixed $0<t\le T$, a lower bound of the form
$c\e\log(t/\e)-C_T\e$ with $c>0$ suffices to establish sharpness
in the logarithmic cases, since $\log(t/\e)=|\log\e|+\log t$.
Taking $t=T$ also gives sharpness on $[0,T]$.

Each example extends to $\R^n$ by taking $g^{(n)}(x)=g(x_1)$ and $V^{(n)}(y)=V(y_1)$.
Indeed, the one-dimensional corrector $\chi(y_1,p)$ solves the
$n$-dimensional cell problem at $pe_1$, so
$\Hbar^{(n)}(pe_1)=\Hbar^{(1)}(p)$. The one-dimensional solutions, extended
constantly in the remaining coordinates, therefore solve the corresponding
$n$-dimensional problems. Uniqueness gives the same spatial supremum norm
of the error in every dimension.

\subsection{Constant potentials in the superquadratic regime}

Adding $V_0t$ to both solutions reduces $V\equiv V_0$ to $V=0$. In this case
\[
 q=\frac{m}{m-1}\in(1,2),\qquad
 \overline H=F,\qquad \overline L(a)=L(a)=\frac{|a|^q}{q}.
\]

\begin{prop}\label{prop:opt-power}
Let $m>2$, $q=m/(m-1)$, $V=0$, and $g(x)=\min\{|x|,1\}$. There exist $c_m,C_m>0$ such that, whenever $\varepsilon\le t$ and $\varepsilon t\le4$,
\begin{equation}\label{eq:opt-power}
 c_m\varepsilon^{q/2}t^{1-q/2}
 \le u^\varepsilon(0,t)-u(0,t)
 \le C_m\varepsilon^{q/2}t^{1-q/2}.
\end{equation}
\end{prop}

\begin{proof}
At $x=0$ the two terms in \eqref{eq:opt-hl} are nonnegative and both vanish at $z=0$. Hence $u(0,t)=0$. Let $B$ be standard Brownian motion and let $\mathcal A_t$ be the progressively measurable controls satisfying $\mathbb E\int_0^t|\alpha_s|^q\,ds<\infty$. The stochastic representation (Proposition~\ref{csp:prop:representation}) gives
\begin{equation}\label{eq:opt-control}
 u^\varepsilon(0,t)=\inf_{\alpha\in\mathcal A_t}J_t(\alpha),\qquad
 J_t(\alpha)=\mathbb E\!\left[\phi(X_t^\alpha)
                  +\frac1q\int_0^t|\alpha_s|^q\,ds\right],
\end{equation}
where $X_s^\alpha=\int_0^s\alpha_\tau\,d\tau+\sqrt{2\varepsilon}\,B_s$.

Fix $\alpha\in\mathcal A_t$. For $0\le r\le1$, put
\[
 a_r=\sqrt{t/\varepsilon}\,\alpha_{tr},\qquad
 W_r=t^{-1/2}B_{tr},\qquad A=\int_0^1a_r\,dr,\qquad G=\sqrt2\,W_1 .
\]
Then $W$ is standard Brownian motion, $G\sim\mathcal N(0,2)$, and the change of variables $s=tr$ gives
\[
 X_t^\alpha=\sqrt{\varepsilon t}\,(A+G),\qquad
 \int_0^t|\alpha_s|^q\,ds
 =\varepsilon^{q/2}t^{1-q/2}\int_0^1|a_r|^q\,dr.
\]
Using $\phi(x)=\min\{|x|,1\}$ in \eqref{eq:opt-control}, we obtain the exact identity
\[
 \frac{J_t(\alpha)}{\varepsilon^{q/2}t^{1-q/2}}
 =\mathbb E\!\left[\lambda\min\{|A+G|,\ell\}
                     +\frac1q\int_0^1|a_r|^q\,dr\right],
\]
where $\lambda=(t/\varepsilon)^{(q-1)/2}$ and $\ell=(\varepsilon t)^{-1/2}$. The restrictions on $t$ give $\lambda\ge1$ and $\ell\ge\tfrac12$.

Consider the event $E=\{1\le|G|\le2\}$, whose probability is a fixed positive number because $G\sim\mathcal N(0,2)$. On $E$, if $|A|\le\tfrac12$, then $|A+G|\ge\tfrac12$, so the terminal term is at least $\tfrac12$. If $|A|>\tfrac12$, Jensen's inequality on $[0,1]$ gives
\[
 \frac1q\int_0^1|a_r|^q\,dr\ \ge\ \frac{|A|^q}{q}
 \ >\ \frac{2^{-q}}q .
\]
The cost is nonnegative off $E$. Taking expectations therefore gives, for every $\alpha\in\mathcal A_t$,
\[
 J_t(\alpha)\ge
 \mathbb P(E)\min\{\tfrac12,2^{-q}/q\}\,
 \varepsilon^{q/2}t^{1-q/2}.
\]
Taking the infimum in \eqref{eq:opt-control} proves the lower bound in \eqref{eq:opt-power}.

For the upper bound, choose a control that pins the process at zero at
time $t$. For $0\le s<t$ define
\[
 X_s=\sqrt{2\varepsilon}\,(t-s)\int_0^s\frac{dB_r}{t-r},
 \qquad \alpha_s=-\frac{X_s}{t-s}.
\]
The product rule gives $dX_s=\alpha_s\,ds+\sqrt{2\varepsilon}\,dB_s$. The control is centered Gaussian at each $s<t$, with variance $2\varepsilon\int_0^s(t-r)^{-2}\,dr=2\varepsilon s/[t(t-s)]$. Writing $M_q=\mathbb E|N|^q$ for $N\sim\mathcal N(0,1)$ gives
\[
 \frac1q\,\mathbb E\int_0^t|\alpha_s|^q\,ds
 =\frac{2^{q/2}M_q}{q}\,\varepsilon^{q/2}t^{1-q/2}
       \int_0^1 r^{q/2}(1-r)^{-q/2}\,dr .
\]
The integral is finite since $q<2$. Thus $\alpha$ is admissible (set $\alpha_t=0$) and $\int_0^t|\alpha_s|\,ds<\infty$ almost surely. The integrated state equation and continuity of $B$ give an almost sure limit $X_t$ as $s\uparrow t$. Since $\mathbb E|X_s|^2=2\varepsilon s(t-s)/t\to0$, this limit equals zero almost surely. Hence $\phi(X_t)=0$, and inserting this control in \eqref{eq:opt-control} gives the upper bound.
\end{proof}

Here $q/2=m/[2(m-1)]$ and $1-q/2=(m-2)/[2(m-1)]$, the exponents in Theorem~\ref{thm:const_V_super}.
%\eqref{eq:rate_const_V_super}. 
%For fixed $t>0$, both restrictions in Proposition~\ref{prop:opt-power} hold for all sufficiently small $\varepsilon$. For example, $m=4$ gives the order $\varepsilon^{2/3}t^{1/3}$.

\subsection{Nonconstant potentials in the superquadratic regime}

Assume $m>2$ and define
\[
    V_m(y)=2\pi\cos(2\pi y)-\frac{|\sin(2\pi y)|^m}{m}.
\]
Direct substitution in \eqref{eq:opt-cell} at $p=0$ gives
\[
    \chi(y,0)=-\frac{\cos(2\pi y)}{2\pi},\qquad
    q_0(y):=\chi_y(y,0)=\sin(2\pi y),\qquad \overline H(0)=0 .
\]
Since $F$ and $V_m$ are even, $y\mapsto\chi(-y,p)$ solves the cell problem at $-p$ with the same constant. Thus $\overline H$ is even, and convexity gives $\overline H(0)=\min\overline H$. By Legendre duality, $\overline L(0)=-\min\overline H=0$ and $\overline L(v)\ge-\overline H(0)=0$. Choosing $z=0$ in \eqref{eq:opt-hl} gives $u(0,t)=0$ for $g=\phi$.

We later prove the following proposition showing the estimate in Theorem~\ref{thm:nonconst_V_super} is optimal.

\begin{prop}\label{prop:opt-nonconstant}
Let $V=V_m$ and $g=\phi$. There exists $c_m>0$ such that for every $T>0$ there is a constant $C_{m,T}$ for which
\begin{equation}\label{eq:opt-log-super}
    u^\varepsilon(0,t)-u(0,t) \ge c_m\varepsilon\log(t/\varepsilon)-C_{m,T}\varepsilon,
    \qquad \varepsilon\le t\le T .
\end{equation}
\end{prop}

Introduce $y=x/\varepsilon$, $s=t/\varepsilon$, and set
\[
    U(y,s)=\varepsilon^{-1}u^\varepsilon(\varepsilon y,\varepsilon s),
    \qquad G_\varepsilon(y)=\varepsilon^{-1}\phi(\varepsilon y)=\min\{|y|,\varepsilon^{-1}\}.
\]
Since $U_s=u^\varepsilon_t$, $U_y=u^\varepsilon_x$, and $U_{yy}=\varepsilon u^\varepsilon_{xx}$, \eqref{eq:opt-micro} becomes
\begin{equation}\label{eq:opt-micro-rescaled}
 U_s+F(U_y)+V_m(y)=U_{yy},\qquad U(\cdot,0)=G_\varepsilon .
\end{equation}

The following lemma gives a Lipschitz estimate in space and time for the solution of~\eqref{eq:opt-micro-rescaled} with smoothed initial data, with a constant independent of $\e$ and time.
\begin{lem}\label{opt:slopelemma}
Let $k(y)=(2\pi)^{-1/2}e^{-y^2/2}$, let $\widetilde G=k*G_\varepsilon$, and let $\widetilde U$ solve \eqref{eq:opt-micro-rescaled} with initial data $\widetilde G$. Set $K=1+1/m+\|V_m\|_\infty$ and $D=K+\|V_m\|_\infty$. For every $Q>1$ with $F(Q)>D$ and every $s>0$,
\[
 \|U-\widetilde U\|_\infty\le1,\qquad
 |\widetilde U_s|\le K,\qquad |\widetilde U_y|\le Q .
\]
\end{lem}

\begin{proof}
Since $G_\varepsilon$ is $1$-Lipschitz, convolution gives $\|\widetilde G-G_\varepsilon\|_\infty \le 1$. Comparison gives the first estimate.

Also, by Young's convolution inequality, we obtain
\[
\|\widetilde G'\|_\infty\le\|k\|_{L^1}=1, \qquad \|\widetilde G''\|_\infty\le\|k'\|_{L^1}=\sqrt{2/\pi}<1.
\]

Fix $R>Q$ and extend $F|_{[-R,R]}$ to an even convex $C^2$ function $F_R$ with bounded derivative, by tapering its second derivative to zero outside $[-R,R]$. Let $U_R$ solve the modified equation with data $\widetilde G$. 

Since $|-\widetilde G''+F_R(\widetilde G')+V_m|\le K$, $\widetilde G-Ks$ and $\widetilde G+Ks$ are a subsolution and a supersolution of~\eqref{eq:opt-micro-rescaled}, respectively. Then, comparison gives
\[
 \|U_R(\cdot,s+h)-U_R(\cdot,s)\|_\infty
 \le\|U_R(\cdot,h)-\widetilde G\|_\infty\le Kh,
 \qquad s,h>0.
\]
It follows that $|\partial_s U_R|\le K$.

Write $r=\partial_y U_R$. Differentiation gives
\[
    r_s-r_{yy}+F_R'(r)r_y=-V_m'(y),\qquad r(\cdot,0)=\widetilde G'.
\]
Since the drift term is bounded, comparison implies that $\pm(1+s\|V_m'\|_\infty)$ bounds $r$ on each fixed-time slice. The same time slice of the equation for $U_R$ gives
\begin{equation}\label{opt:slopeode}
    r_y=\partial_s U_R+F_R(r)+V_m\ge F_R(r)-D .
\end{equation}
Since $r_y\ge F(Q)-D>0$ wherever $|r|\ge Q$, a value above $Q$ forces $r$ to grow at least linearly to the right, and a value below $-Q$ forces it to decrease to the left. Both contradict the fixed-time bound, and hence $|\partial_y U_R|\le Q<R$. Since $F_R=F$ along this solution, uniqueness gives $U_R=\widetilde U$.
\end{proof}

The following lemma estimates the diffusion on $\mathbb R$ associated with the periodic drift, which is proved in~\cite[Proposition 1.4]{nadin2026}. Extending the invariant density periodically from $\mathbb T$ to $\mathbb R$ allows us to measure spreading across cells.

\begin{lem}\label{lem:opt-kernel}
Let $b\in C^1(\mathbb T)$ and let $P_s$ be the semigroup on $\mathbb R$ generated by $-L_b$, where $L_bf=-f''+bf'$. There exists $C_b>0$ such that for all $s>0$ and $h\in L^1(\mathbb R)$,
\begin{equation}\label{eq:opt-kernel}
 \|P_sh\|_\infty\le C_b s^{-1/2}\|h\|_{L^1(\mathbb R)} .
\end{equation}
\end{lem}

\begin{proof}
Let \(\rho\) be the positive periodic invariant density in Lemma~\ref{app:eq:invariant-density} and set \(J=\rho'+b\rho\), which is constant. Multiplying the equation for \(v=P_s h\) by \(\rho\) gives
\[
    \rho v_s-(\rho v_y)_y+Jv_y=0,\qquad v(\cdot,0)=h.
\]
This is a canonical equation in~\cite{nadin2026} with \((\nu,a,W)=(\rho,1,J)\).
\end{proof}

With the Cole–Hopf transform, we use the diffusion estimate in Lemma~\ref{lem:opt-kernel} to obtain a logarithmic lower bound for the quadratic equation with initial data \(G_\varepsilon\).

\begin{lem}\label{lem:opt-cole}
Let $A>0$, $b\in C^1(\mathbb T)$, and let $Z$ solve
\[
 Z_s-Z_{yy}+bZ_y+A|Z_y|^2=0,\qquad Z(\cdot,0)=G_\varepsilon .
\]
For every $T>0$, $y\in\mathbb R$, and $1\le s\le T/\varepsilon$,
\begin{equation}\label{eq:opt-cole}
 Z(y,s)\ge\frac{1}{2A}\log s-C_{A,b,T}.
\end{equation}
\end{lem}

\begin{proof}
The transform $f=e^{-AZ}$ satisfies $f_s-f_{yy}+bf_y=0$, so 
\[
    Z(y,s)=-A^{-1}\log[P_s(e^{-AG_\varepsilon})(y)].
\]
Using $e^{-AG_\varepsilon(y)}\le e^{-A|y|}+e^{-A/\varepsilon}$, $P_s1=1$, and $\|e^{-A|\cdot|}\|_{L^1}=2/A$, Lemma~\ref{lem:opt-kernel} gives
\begin{equation}\label{eq:opt-cole-tail}
 P_s(e^{-AG_\varepsilon})(y)\le\frac{2C_b}{A\sqrt s}+e^{-A/\varepsilon}.
\end{equation}
For $s\le T/\varepsilon$, $\sqrt{s}\,e^{-A/\varepsilon}$ is bounded uniformly in $\varepsilon$. The right-hand side of \eqref{eq:opt-cole-tail} is therefore at most $C_{A,b,T}s^{-1/2}$. Taking $-A^{-1}\log$ gives~\eqref{eq:opt-cole}.
\end{proof}

\begin{proof}[Proof of Proposition~\ref{prop:opt-nonconstant}]
Set $W=\widetilde U-\chi(\cdot,0)$. Subtracting \eqref{eq:opt-cell} from the equation for $\widetilde U$ gives
\[
    W_s-W_{yy}+F(q_0+W_y)-F(q_0)=0 .
\]
Both $q_0$ and $q_0+W_y=\widetilde U_y$ lie in $[-Q,Q]$ by Lemma~\ref{opt:slopelemma}. Set $b_0=F'(q_0)\in C^1(\mathbb T)$. Convexity and Taylor's formula give
\[
 0\le F(q_0+W_y)-F(q_0)-b_0W_y\le A|W_y|^2,
 \qquad A=(m-1)Q^{m-2}/2 .
\]
Thus $W_s-W_{yy}+b_0W_y+A|W_y|^2\ge0$. Since $W(\cdot,0)\ge G_\varepsilon-1-\|\chi(\cdot,0)\|_\infty$, comparison and Lemmas~\ref{opt:slopelemma} and~\ref{lem:opt-cole} yield
\[
    U(0,s)\ge\frac{1}{2A}\log s-C_{m,T},\qquad 1\le s\le T/\varepsilon .
\]
Now $u(0,t)=0$ and $u^\varepsilon(0,t)=\varepsilon U(0,t/\varepsilon)$ give \eqref{eq:opt-log-super} with $c_m=1/(2A)$.
\end{proof}

\subsection{Constant and nonconstant potentials in the subquadratic regime}

Let $1<m<2$. We prove sharpness in Theorem~\ref{thm:subquadratic}
for both constant and nonconstant potentials. We tilt the cusp so that
the corrected slopes stay away from the singularity of $F''$ at zero.
To work directly with bounded initial data, we use a soft minimum to
cap the lower barrier.

For $j\in\{0,1\}$, write $\Hbar_j$ and $\Lbar_j=\Hbar_j^*$ for the effective
Hamiltonian and Lagrangian associated with $V_j$. We take
\[
 \begin{aligned}
 p_0&=1, & \chi_0&=0, & E_0&=1/m,\\
 p_1&=2, & \chi_1(y)&=-\frac{\cos(2\pi y)}{2\pi}, & E_1&=0,
 \end{aligned}
\]
with
\[
 V_0=0,\qquad V_1(y)=2\pi\cos(2\pi y)-\frac{(2+\sin(2\pi y))^m}{m}.
\]
The corrected slopes $q_j=p_j+\chi_j'$ are $q_0=1$ and
$q_1(y)=2+\sin(2\pi y)$. Direct substitution gives
\begin{equation}\label{eq:opt-tilted-cell}
 -\chi_j''+F(q_j)+V_j=E_j=\overline H_j(p_j),\qquad
 1\le q_j\le3,\qquad j\in\{0,1\}.
\end{equation}
In particular, each profile stays in a region where $F$ is smooth.
Set $b_j=F'(q_j)=q_j^{m-1}$ and let $\rho_j$ be the normalized invariant
density for $\partial_{yy}-b_j\partial_y$. The characteristic speeds are
\begin{equation}\label{eq:opt-speed}
 v_j=\overline H_j'(p_j)=\int_{\mathbb T}b_j\rho_j\,dy,\qquad
 v_0=1,\qquad 1\le v_1\le3^{m-1}.
\end{equation}
Indeed, the implicit function argument in Appendix~\ref{app:corrector-regularity}
applies locally at $p_j$, since the corrected slopes remain positive in a
small $\R\times C^1(\T)$ neighborhood of $(p_j,\chi_j)$.
Writing $\dot\chi_j$ for the momentum derivative of the corrector there,
we obtain
\[
  -\dot\chi_j''+b_j\dot\chi_j'+b_j=\Hbar_j'(p_j).
\]
Integration against $\rho_j$ gives \eqref{eq:opt-speed} since
$\rho_j''+(b_j\rho_j)'=0$.

\begin{lem}\label{lem:opt-remainder}
If $1<m<2$, $a\ge1$, and $r\in\mathbb R$, then
\begin{equation}\label{eq:opt-remainder}
 0\le F(a+r)-F(a)-F'(a)r\le\tfrac12 a^{m-2}r^2\le\tfrac12r^2.
\end{equation}
\end{lem}

\begin{proof}
Convexity gives the lower bound. The tangent inequality for the concave
function $s\mapsto s^{m/2}$ at $a^2>0$ gives
\[
 s^{m/2}\le a^m+\tfrac m2a^{m-2}(s-a^2),\qquad s\ge0.
\]
Take $s=(a+r)^2$ and divide by $m$. Since $F'(a)=a^{m-1}$ and
$a^{m-2}\le1$, this gives \eqref{eq:opt-remainder} for every $r$, including
increments that cross zero.
\end{proof}

\begin{prop}\label{prop:opt-tilted}
Fix $T>0$ and set $M=7T$. For $j\in\{0,1\}$, let
\[
  g_j(x)=\max\{-M,\min\{p_jx+\phi(x),M\}\}, 
\]
with $\phi(x) = \min\{|x|,1\}$.
Both functions are bounded and $3$-Lipschitz. Let $u_j^\e$ and $u_j$ be
the microscopic and effective solutions for $(V_j,g_j)$, respectively.
There exists $C_{m,T}>0$ such that, for $j=0,1$,
\begin{equation}\label{eq:opt-tilted}
  u_j^\e(v_jt,t)-u_j(v_jt,t)
  \ge \e\log(t/\e)-C_{m,T}\e,
  \qquad \e\le t\le T.
\end{equation}
\end{prop}

\begin{proof}
Fix $j$ and suppress the index. By Lemma~\ref{sq:lem:momentum-bounds}
and \eqref{sq:eq:effective-comparison}, $\Hbar$ is the locally uniform limit
of convex functions and is therefore convex. Since $v=\Hbar'(p)$, equality
holds in Fenchel's inequality at $(p,v)$. Taking $z=0$ in
\eqref{eq:opt-hl} and using $g(0)=0$, we obtain
\[
  u(vt,t)\le t\Lbar(v)=pvt-Et.
\]
Thus it suffices to bound the viscous solution from below relative to $pvt-Et$.

Introduce the cell wave and the quadratic operator
\[
  P^\e(x,t)=px-Et+\e\chi(x/\e),\qquad
  \mathcal Q[f]=f_t-\e f_{xx}+b(x/\e)f_x+\tfrac12|f_x|^2.
\]
By \eqref{eq:opt-tilted-cell} and Lemma~\ref{lem:opt-remainder},
\[
  (P^\e+f)_t-\e(P^\e+f)_{xx}+F((P^\e+f)_x)+V(x/\e)
  \le \mathcal Q[f].
\]
Let $S(x,t)=\e Z(x/\e,t/\e)$, where $Z$ is given by
Lemma~\ref{lem:opt-cole} with drift $b$ and $A=1/2$. Then
$\mathcal Q[S]=0$ and $S(\cdot,0)=\phi$. The affine function
$D(x)=M-px$ satisfies
\[
  \mathcal Q[D]=-p\,b(x/\e)+p^2/2\le0
\]
because $b\ge1$ and $p\in\{1,2\}$. Take the soft minimum
\[
  W=-2\e\log\bigl(e^{-S/(2\e)}+e^{-D/(2\e)}\bigr).
\]
The Cole--Hopf identity
\[
  (\partial_t-\e\partial_{xx}+b(x/\e)\partial_x)e^{-f/(2\e)}
  =-\frac{e^{-f/(2\e)}}{2\e}\mathcal Q[f]
\]
and linearity give $\mathcal Q[W]\le0$ for $t>0$. Moreover,
\[
  \min\{S,D\}-2\e\log 2\le W\le\min\{S,D\}.
\]
Thus $\underline u=P^\e+W-\e\|\chi\|_\infty$ is a subsolution
bounded above by $M-Et$, and
\[
  \underline u(x,0)\le px+\min\{\phi(x),M-px\}
  =\min\{px+\phi(x),M\}\le g(x).
\]
Comparison as in Appendix~\ref{app:comparison} gives
$\underline u\le u^\e$.

For $\e\le t\le T$, Lemma~\ref{lem:opt-cole} yields
$S(vt,t)\ge\e\log(t/\e)-C_{m,T}\e$. By \eqref{eq:opt-speed},
$pv\le 2\cdot3^{m-1}\le6$, so
\[
  D(vt)=7T-pvt\ge T\ge t\ge \e\log(t/\e).
\]
Consequently,
\[
  u^\e(vt,t)-u(vt,t)
  \ge W(vt,t)-2\e\|\chi\|_\infty
  \ge \e\log(t/\e)-C_{m,T}\e,
\]
which proves \eqref{eq:opt-tilted}.
\end{proof}

\begin{rem}[The quadratic endpoint]\label{rem:opt-quadratic}
For $m=2$, Liu, Tran, and Yu~\cite[Theorem~1.1 and Remark~3.7]{LTY}
established the sharp uniform rate $O(\e|\log\e|)$ on fixed time intervals
for bounded Lipschitz initial data. Their example uses $V\equiv0$.
For the constant-potential lower bound, see also~\cite[Proposition~4.4(iii)]{QSTY}.

The proof of Proposition~\ref{prop:opt-tilted} gives \eqref{eq:opt-tilted}
for both $V_0$ and $V_1$ at $m=2$. Indeed, $\Hbar_j$ is convex by
Remark~\ref{rem:quadratic-envelope}, and the quadratic remainder in
Lemma~\ref{lem:opt-remainder} is exactly $r^2/2$.
\end{rem}

\section{Methodology and author contributions}

This project was initiated at the Open Problems Forum of the 2026 PDE Summer School at the University of California, Irvine, and continued in our PDE reading seminar in Fall 2026. During the first three weeks of the seminar, Seho Park and Hung Vinh Tran presented introductory material. In the meantime, the authors engaged in a series of discussions with GPT, providing mathematical guidance and using its suggestions to generate an initial draft of the proof. The authors then met weekly to verify and refine the argument together. 

Seho Park led and organized the project and proposed its main ideas. All five authors presented and explained parts of the work, provided their own ideas, contributed to the discussions, and rewrote the paper. The authors are listed alphabetically. 

\medskip
\noindent\textbf{Project presentations.}
\begin{itemize}
  \item Yiwei Chen and Junkai Qi gave one talk each on the superquadratic regime with a constant potential, Section~\ref{sec:const_V_super}.
  \item Seho Park gave one talk on the superquadratic regime with a nonconstant potential, Section~\ref{sec:nonconst_V_super}.
  \item Adrian D.~Calderon gave two talks on the subquadratic regime, Section~\ref{sec:subquadratic}.
  \item Luoyueping Chen gave two talks on examples, Section~\ref{sec:examples}.
\end{itemize}

We thank the organizers of the summer school, Professors Inwon Kim, Connor Mooney, and Yifeng Yu, for their great organization, kindness, and hospitality.

\appendix\label{A}
\section{Alternative Proof of Upper Bound Using Stochastic Representation Formula}
Here we give an alternative proof of convergence upper bound using representation formula for superquadratic regime with constant potential ($m>2$, $q=\frac{m}{m-1}\in(1,2)$). Here we adapt the settings in section~\ref{sec:const_V_super}, and present the following technical lemma to obtain estimate on the Lagrangian. This lemma is useful when comparing the Lagrangian cost of two representation formulas.
\begin{lem}\label{lemma on Lagrangian}
    There exists $C_q>0$ only depends on $q$, such that for any $ a,b\in\R^n$, \begin{equation}
        L(a+b)\leq L(a)+DL(a)\cdot b+C_q|b|^q.
    \end{equation}
\end{lem}
\begin{proof}
    A direct calculation gives the gradient and Hessian \begin{equation}\label{Grad_and_Hessian}
        D L(a) = a|a|^{q-2},\quad D^2L(a) = |a|^{q-2}I+(q-2)|a|^{q-4}(a\otimes a).
    \end{equation}
    Without loss of generality assume both $a$ and $b$ are non-zero. Taylor expansion of integral form gives \begin{equation}\label{Taylor}
        L(a+b) = L(a)+DL(a)\cdot b+\int_{0}^{1}(1-t)b^TD^2L(a+tb)b\,dt.
    \end{equation}
    By the form of $D^2L$ we have that the operator norm of $D^2L(a)$ is of order $|a|^{q-2}$. Then because $q-2<0$,
    \begin{equation}\label{Hesian}
\begin{aligned}
\int_{0}^{1}(1-t)b^{T}D^{2}L(a+tb)b\,dt
&\leq  |b|^{2}
\int_{0}^{1}|a+tb|^{q-2}\,dt .
\end{aligned}
\end{equation}
    Although $D^2L$ is singular at the origin, the integral form of
Taylor's theorem remains applicable. Indeed, if $a+t_0b=0$ for
some $t_0\in[0,1]$, then
\[
L(a+tb)=\frac{|b|^q}{q}|t-t_0|^q.
\]
Since $q-2>-1$, the second derivative of $t\mapsto L(a+tb)$
is integrable on $[0,1]$, and its first derivative is absolutely
continuous. 

Decompose $a = a_\perp+a_1\cdot b$, where $a_1\in\R$ and $a_1\cdot b$ represents the projection of $a$ on $b$, and $a_\perp$ represents the corresponding orthogonal projection. Since $1<q<2$, \begin{align*}
        \int_{0}^1|a+tb|^{q-2}\,dt& = \int_{0}^{1}|a_\perp+a_1\cdot b+tb|^{q-2}\,dt\\
        &=\int_{0}^{1}\Big[|a_\perp|^2+(a_1+t)^2|b|^2\Big]^{(q-2)/2}\,dt\\
        &\leq \int_{0}^{1}|a_1+t|^{q-2}|b|^{q-2}\,dt\\
        &=|b|^{q-2}\int_{a_1}^{1+a_1}|s|^{q-2}\,ds\leq C_q|b|^{q-2}.
    \end{align*}
    The last inequality is due to $|s|^{q-2}$ has weak singularity at $s=0$, and vanishes as $|s|\to\infty$, hence the integral in the last line can be uniformly bounded by constant $C_q$ depending on $q$ but independent of $a_1$. Combining this with equations~\eqref{Taylor} and~\eqref{Hesian} concludes the proof.
\end{proof}
With the lemma, we are ready to prove the following upper bound estimate:\begin{theorem}
    For all $g$ globally Lipschitz, $x\in\R^n$, $t>0$, we have \begin{equation}
        u^{\epsilon}(x,t)-u(x,t)\leq C\epsilon^{q/2}t^{1-q/2}.
    \end{equation}
    where $C$ depends on $m,n,q$.
\end{theorem}

\begin{proof}
    Fix $\delta>0$ and consider the regularized Brownian bridge $Z_s$ such that \begin{equation}
        dZ_s = -\frac{Z_s}{t+\delta-s}ds+\sqrt{2\epsilon}dB_s,\quad0\leq s\leq t,\quad Z_0 = 0.
    \end{equation}
    The normalized process $\frac{Z_s}{\sqrt{2\varepsilon}}$ has the law of a
standard Brownian bridge that is defined on $[0,t+\delta]$ and
restricted to $[0,t]$. Then there exists  another $\widetilde{B}_{(\cdot)}$, a standard
$n$-dimensional Brownian motion such that,
\begin{equation}
\left( \frac{Z_s}{\sqrt{2\varepsilon}} \right)_{0 \le s \le t}
\overset{\mathrm{law}}{=}
\left(
    \widetilde{B}_s - \frac{s}{t+\delta}\,\widetilde{B}_{t+\delta}
\right)_{0 \le s \le t}.
\end{equation}
Therefore we have the statistics of $Z_s$ as 
\begin{equation}\label{statistics} 
\E(Z_s) = 0,\quad\E\big[(Z_s)_i(Z_s)_j\big]=\delta_{ij}\frac{2\epsilon s(t+\delta-s)}{t+\delta}.
\end{equation}
For $u(x,t)$ in~\eqref{eq:effective}, the Hopf--Lax formula~\eqref{csp:eq:hopf-lax} gives for fixed $(x,t)$ with $t>0$, 
\begin{equation}%\label{cs:eq:hopf-lax} 
 u(x,t)=\min_{y\in\R^n}
       \left\{g(y)+tL\!\left(\frac{x-y}{t}\right)\right\} = \min_{y\in\R^n}
       \left\{g(y)+\frac{|x-y|^q}{qt^{q-1}}\right\}.
\end{equation}
Since $g$ is globally Lipschitz and $L$ is superlinear, the
objective function in the Hopf--Lax formula is continuous and
coercive. Hence, there exists a minimizer $y_0\in\R^n$ such that
\[
u(x,t)=g(y_0)+\frac{|x-y_0|^q}{qt^{q-1}}.
\] From this we construct the process 
\begin{align}
    dX_s = \alpha_sds+\sqrt{2\epsilon}dB_s,\quad X_0 = x,\quad 0\leq s\leq t,
\end{align}
where 
\begin{equation}
    \alpha_s = \frac{y_0-x}{t}-\frac{Z_s}{t+\delta-s},\quad 0\leq s\leq t.
\end{equation}
Since $Z_s$ is continuous and adapted, so is $\alpha_s$.
In particular, $\alpha$ is progressively measurable. Because $q\in (1,2)$ and
\[
\frac{Z_s}{\sqrt{\dfrac{2\epsilon s(t+\delta-s)}{t+\delta}}}
\sim N(\bold{0},I),
\]

\begin{align*}
\int_0^t
\mathbb{E}\left[
    \left|\frac{Z_s}{t+\delta-s}\right|^q
\right]\,ds
&=
\int_0^t
\mathbb{E}\left[
    \left|
    {
        \frac{Z_s}
        {\sqrt{\frac{2\varepsilon s(t+\delta-s)}{(t+\delta)}}}
    }
    \right|^q
\right]
\left(
    \frac{2\varepsilon s(t+\delta-s)}{t+\delta}
\right)^{q/2}
\frac{1}{(t+\delta-s)^q}\,ds
\\
&\leq
C_0\varepsilon^{q/2}
\int_0^t
s^{q/2}(t+\delta-s)^{-q/2}
(t+\delta)^{-q/2}\,ds
\\
&\leq
C_0\varepsilon^{q/2}
\int_0^t
s^{q/2}(t-s)^{-q/2}t^{-q/2}\,ds
\\
&=
C_0\varepsilon^{q/2}
t^{1-q/2}
\int_0^1
r^{q/2}(1-r)^{-q/2}\,dr
\qquad (s=tr)
\\
&\le
C_0\,\varepsilon^{q/2}t^{1-q/2}.
\end{align*}
Above inequality ensures the admissibility of $\alpha_s$, and also gives estimate on $q$-th moment of $\frac{Z_s}{t+\delta-s}$.
By an integration, the constructed process gives $X_t = y_0+Z_t$. 
By Lipschitz continuity and the Cauchy--Schwarz inequality, together with the inequality obtained by Lemma~\eqref{lemma on Lagrangian}, we have the following estimates:
\begin{align*}
\mathbb{E}\left[g(X_t)\right]
&= \mathbb{E}\left[g(y_0+Z_t)\right] \\
&\le g(y_0) + K\,\mathbb{E}\bigl[|Z_t|\bigr] \\
&\le g(y_0) + K\Bigl(\mathbb{E}\bigl[|Z_t|^2\bigr]\Bigr)^{1/2} \\
&= g(y_0) + K\sqrt{\frac{2n\varepsilon t\delta}{t+\delta}}
   \le g(y_0) + K\sqrt{2n\varepsilon\delta}.
\\[1.2ex]
\E\!\left[\int_0^t L(\alpha_s)\,ds\right]
&= \E\!\left[
     \int_0^t L\!\left(\frac{y_0-x}{t}
                       -\frac{Z_s}{t+\delta-s}\right)\,ds
   \right] \\
&\leq \E\!\Biggl[
     \int_0^t \Biggl(
       L\!\left(\frac{y_0-x}{t}\right)
       + DL\!\left(\frac{y_0-x}{t}\right)
         \cdot\left(-\frac{Z_s}{t+\delta-s}\right) \\
&\hspace{7em}
       {}+ C_q\left|\frac{Z_s}{t+\delta-s}\right|^q
     \Biggr)\,ds
   \Biggr]\\
&= t L\!\left(\frac{y_0-x}{t}\right)
   + C_q\int_0^t
     \E\!\left[\left|\frac{Z_s}{t+\delta-s}\right|^q\right]\,ds .
\end{align*}

Consequently, setting $C = C_0\cdot C_q$ and by formula~\eqref{csp:eq:stochastic-representation}, 
\begin{equation}
u^\varepsilon(x,t)
\leq \E \left[g(X_t)+\int_{0}^t L(\alpha_s)ds \right]\leq
u(x,t)
+
K\sqrt{2n\epsilon\delta}
+
C\varepsilon^{q/2}t^{1-q/2}.
\end{equation}

Sending $\delta\to 0^+$ concludes the desired inequality.

\end{proof}

\section{The truncated Hopf--Lax formula} 
\label{app:truncated-hopf-lax}

We prove Lemma~\ref{nc:lem:truncation} in a form that also applies to the regularized effective Hamiltonian in Section~\ref{sec:subquadratic}. For the usual Hopf--Lax formula, see \cite[Section~3.3]{EvansBook}.

\begin{lem}\label{app:lem:general-truncation}
Let $h\in C^1(\R^n)$ be strictly convex and superlinear, let $g$ be globally $K$-Lipschitz, and fix $R>K$. Set $P_R=[-R,R]^n$ and
\[
    L(v)=\sup_{p\in\R^n}\{p\cdot v-h(p)\},
    \qquad \Lbar_R(v)=\max_{p\in P_R}\{p\cdot v-h(p)\}.
\]
For every $x\in\R^n$ and $t>0$,
\begin{equation}\label{app:eq:truncatedHL}
    \min_y\left\{g(y)+tL\left(\frac{x-y}{t}\right)\right\}
    =\min_y\left\{g(y)+t\Lbar_R\left(\frac{x-y}{t}\right)\right\}.
\end{equation}
If $y^*$ minimizes the expression on the right, then the maximizing momentum in $\Lbar_R((x-y^*)/t)$ has norm at most $K$.
\end{lem}

\begin{proof}
Fix $x\in\R^n$ and $t>0$. Choosing $p=Rv/|v|$ for $v\ne0$ gives $\Lbar_R(v)\ge R|v|-\max_{P_R}h$, and the same bound holds at $v=0$. Consequently,
\[
    g(y)+t\Lbar_R\left(\frac{x-y}{t}\right)
    \ge g(x)+(R-K)|x-y|-t\max_{P_R}h.
\]
The truncated objective is continuous and coercive, so it has a minimizer $y^*$.

Strict convexity of $h$ gives a unique maximizer $p(v)$ defining $\Lbar_R(v)$. The map $p(v)$ is continuous by compactness of $P_R$ and uniqueness of the maximizer. Evaluating at the maximizers for $v$ and $v+a$ gives
\[
    p(v)\cdot a\le \Lbar_R(v+a)-\Lbar_R(v)\le p(v+a)\cdot a,
\]
so $D\Lbar_R(v)=p(v)$. Put $v^*=(x-y^*)/t$ and $p^*=p(v^*)$. For any unit vector $e$ and $s>0$, minimality at $y^*$ gives
\[
    0\le g(y^*+se)-g(y^*)+t\bigl(\Lbar_R(v^*-se/t)-\Lbar_R(v^*)\bigr)
    \le Ks-s\,p^*\cdot e+o(s).
\]
Letting $s\downarrow0$ gives $p^*\cdot e\le K$ for every such $e$, hence $|p^*|\le K$.

Since $K<R$, the maximizer $p^*$ is interior to $P_R$ and satisfies $Dh(p^*)=v^*$. Convexity of $h$ makes $p^*$ a maximizer over all of $\R^n$, so $\Lbar_R(v^*)=L(v^*)$. Since $\Lbar_R\le L$ everywhere, the two minima agree and the full minimum is also attained at $y^*$.
\end{proof}

\section{Uniform estimates for periodic drift operators}
\label{app:periodic-drift}

We record the estimates and tools used in Section~\ref{sq:subsec:upper}. Their constants depend only on a bound for the drift, which is essential when $\eta\to0^+$. In dimension one, the Harnack estimates below follow by extending the functions and coefficients independently of a second coordinate and applying the two-dimensional estimates on balls. Throughout this appendix, $\T^n=\R^n/\mathbb Z^n$ has volume one and
\[
    \mathcal L=-\Delta+b\cdot D.
\]

\begin{lem}\label{app:lem:invariant-density}
Let $b\in C^1(\T^n;\R^n)$ with $\|b\|_\infty\le M$. There is a unique normalized positive invariant density $\rho$, satisfying
\begin{equation}\label{app:eq:invariant-density}
    -\Delta\rho-\operatorname{div}(b\rho)=0,
    \qquad \int_{\T^n}\rho\dd y=1.
\end{equation}
Moreover, there are $c=c(n,M)>0$ and $C=C(n,M)$ such that
\[
    c\le\rho\le C\quad\text{on }\T^n,
\]
and $\int_{\T^n}\mathcal L\varphi\,\rho\dd y=0$ for every smooth periodic $\varphi$.
\end{lem}

\begin{proof}
Existence, positivity, and uniqueness follow from the Fredholm alternative and the strong maximum principle for the periodic uniformly elliptic operator; this is the invariant density used in \eqref{nc:eq:density}. Testing against any smooth periodic $\varphi$ and integration by parts gives the last identity.

For the uniform bounds, we consider the divergence form
\[
    -\operatorname{div}(D\rho+b\rho)=0.
\]
The Harnack inequality for divergence-form equations with bounded lower-order coefficients, applied to the periodic extension on a fixed ball containing a fundamental cube, gives
\[
    \sup_{\T^n}\rho\le C_H(n,M)\inf_{\T^n}\rho;
\]see~\cite[Theorem~8.20]{GilbargTrudinger2001}. Since $\int_{\T^n}\rho\dd y=1$, we have $\inf\rho\le1\le\sup\rho$, and hence $C_H^{-1}\le\rho\le C_H$. In particular, this estimate does not involve $Db$.
\end{proof}

\begin{prop}\label{app:prop:one-sided-drift}
Let $b\in L^\infty(\T^n;\R^n)$ with $\|b\|_\infty\le M$, and let $w\in W^{2,\ell}(\T^n)$ for some $\ell>\max\{n,2\}$. If
\[
    \int_{\T^n}w\dd y=0,
    \qquad \mathcal Lw\le\alpha\quad\text{a.e. on }\T^n,
    \qquad \alpha\ge0,
\]
then
\begin{equation}\label{app:eq:one-sided-drift}
    \sup_{\T^n}w\le C(n,M)\alpha.
\end{equation}
\end{prop}

\begin{proof}
Let $A=\max_{\T^n}w$ and choose $y_0$ with $w(y_0)=A$. Set $v=A-w$. Then $v\ge0$, $v(y_0)=0$, and $\mathcal Lv\ge-\alpha$. Extend $b,w,v$ periodically to $\R^n$. The weak Harnack inequality with exponent one gives
\begin{equation}\label{app:eq:weak-harnack}
    \frac{1}{|B_{2r}(y_0)|}\int_{B_{2r}(y_0)}v\dd y
    \le C(n,Mr)\left(\inf_{B_r(y_0)}v+r^2\alpha\right);
\end{equation}see~\cite[Theorem~8.18]{GilbargTrudinger2001}, applied with first-order coefficient $-b$ and constant source $\alpha$ on $B_{4r}(y_0)$. The infimum is zero. Take $r=\sqrt n$ and the fundamental cube $Q_{y_0}=y_0+[-1/2,1/2]^n\subset B_{2r}(y_0)$. Periodicity and the zero-mean normalization give
\[
    A=\int_{Q_{y_0}}(A-w)\dd y
      =\int_{Q_{y_0}}v\dd y
      \le\int_{B_{2r}(y_0)}v\dd y
      \le C(n,M)\alpha.
\]
This proves \eqref{app:eq:one-sided-drift}.
\end{proof}

\begin{cor}\label{app:cor:drift-inverse}
Under the assumptions on $b,w$ in Proposition~\ref{app:prop:one-sided-drift}, if $\int_{\T^n}w\dd y=0$ and $\mathcal Lw\in L^\infty$, then
\[
    \|w\|_\infty\le C(n,M)\|\mathcal Lw\|_\infty.
\]
\end{cor}

\begin{proof}
Apply Proposition~\ref{app:prop:one-sided-drift} to $w$ and $-w$ with $\alpha=\|\mathcal Lw\|_\infty$.\end{proof}

\section{Comparison principle for globally Lipschitz data}\label{app:comparison}

Fix a mollification $g_*$ of $g$ at unit scale. Then $g-g_*$, $Dg_*$, and $D^2g_*$ are bounded. For each Cauchy equation considered here, written as $v_t+G(x,Dv)=\nu\Delta v$ with $\nu\ge0$, the shifted unknown $v-g_*$ has bounded initial data and Hamiltonian $G(x,p+Dg_*)-\nu\Delta g_*$. With $A=\|g-g_*\|_\infty$ and $C\ge\|G(\cdot,Dg_*)-\nu\Delta g_*\|_\infty$, the functions $-A-Ct$ and $A+Ct$ are respectively a subsolution and a supersolution of the shifted equation. Thus the Cauchy solutions satisfy $v-g\in L^\infty(\R^n\times[0,T])$ for each $T<\infty$. 

Comparison for the shifted equation applies to subsolutions bounded above and supersolutions bounded below on each finite time slab~\cite[Theorem~2.3]{AT}. 

In the envelope arguments of Sections~3 and~4, testing with the appropriate corners of the momentum cube gives a lower bound $R|x-z|-C_T$ for the upper barrier and an upper bound $-R|x-z|+C_T$ for the lower barrier, with $z$ the respective base or target point. Since $R>\operatorname{Lip}(g)$, the upper barrier minus $g_*$ is bounded below and the lower barrier minus $g_*$ is bounded above on each finite time slab.

\section{Regularity of the normalized corrector}\label{app:corrector-regularity}

\begin{prop}\label{app:prop:corrector-regularity}
Let $V\in W^{1,\infty}(\T^n)$. Write $F_*$ for either $F(p)=|p|^m/m$ with $m\ge2$, or the regularized kinetic energy $F_\eta$ of Section~\ref{sec:subquadratic} with $1<m<2$ and fixed $\eta>0$. Let $(\chi_*,h_*)$ be the normalized corrector and effective Hamiltonian for $F_*+V$. For every finite $r>n$,
\[
    p\longmapsto (\chi_*(\cdot,p),h_*(p))
       \in C^2\bigl(\R^n;W^{2,r}(\T^n)\times\R\bigr),
    \qquad \chi_*\in C^2(\T^n\times\R^n).
\]
For each $p$, the first momentum derivatives of $\chi_*(\cdot,p)$ also belong to $W^{3,r}(\T^n)$.
\end{prop}

\begin{proof}
Fix $r>n$. For each fixed $p$, the stationary Lipschitz estimate of \cite[Theorem~3.1]{AT} applies to the cell equation with kinetic term $F_*(p+\cdot)$. Thus $\chi_*(\cdot,p)$ is Lipschitz in $y$. All gradients of touching test functions are then bounded, and the cell equation gives $-C\le\Delta_y\chi_*\le C$ in the viscosity sense for some $C<\infty$. The same inequalities hold distributionally by comparison with harmonic functions on balls. Periodic Poisson regularity yields $\chi_*(\cdot,p)\in W^{2,r}$. The gradient is now continuous, so the cell equation is the Poisson equation with right-hand side $F_*(p+D_y\chi_*)+V-h_*(p)$ for $\Delta_y\chi_*$. This right-hand side belongs to $W^{1,r}$ by the chain rule, so $\chi_*(\cdot,p)\in W^{3,r}$.

Let $X_r$ be the mean-zero subspace of $W^{2,r}(\T^n)$. The map
\[
    (p,w,c)\longmapsto -\Delta_y w+F_*(p+D_yw)+V-c
    \quad\text{from }\R^n\times X_r\times\R\text{ to }L^r(\T^n)
\]
is $C^2$ since $F_*\in C^2$ and $W^{2,r}$ embeds into $C^1$. Its derivative in $(w,c)$ at the normalized solution is $(v,d)\mapsto L_pv-d$, where
\[
    L_p=-\Delta_y+b_p\cdot D_y,
    \qquad b_p=DF_*(p+D_y\chi_*(\cdot,p)).
\]
By the spatial regularity just proved, $b_p\in C^1(\T^n)$. As an operator from $W^{2,r}$ to $L^r$, $L_p$ is a compact perturbation of $-\Delta_y$ and has index zero. Its kernel consists of the constants by the strong maximum principle. The range therefore has codimension one and, by Lemma~\ref{app:lem:invariant-density}, is exactly the set of $f\in L^r$ satisfying $\int_{\T^n} f\rho_p\dd y=0$, where $\rho_p$ is the normalized invariant density of $-L_p$. To solve $L_pv-d=f$, take $d=-\int_{\T^n}f\rho_p\dd y$ and fix the mean of $v$ to be zero. This gives an isomorphism $X_r\times\R\to L^r$.

The implicit function theorem gives $C^2$ dependence on $p$ into $X_r\times\R$. The local branches agree by uniqueness of the normalized solutions. The cell right-hand side $F_*(p+D_y\chi_*)+V-h_*(p)$ depends continuously on $p$ in $W^{1,r}$ by the chain rule and the $W^{2,r}$ continuity of $\chi_*$. The periodic Poisson estimate gives continuity in $W^{3,r}$, hence joint continuity of the pure spatial second derivatives. The mixed and pure momentum derivatives are jointly continuous by the $C^2$ dependence into $W^{2,r}$. Finally, for $a=\partial_e\chi_*$, the differentiated equation reads
\[
    -\Delta_y a=\partial_e h_*-b_p\cdot(e+D_ya).
\]
Its right-hand side lies in $W^{1,r}$ because $b_p\in C^1$ and $a\in W^{2,r}$. The Poisson estimate gives $a\in W^{3,r}$.
\end{proof}

\bibliographystyle{naturemag}
\bibliography{ref}

\end{document}